\documentclass[12pt,reqno]{amsart}
\usepackage[utf8]{inputenc}
\usepackage[margin=2.5cm]{geometry}
\usepackage{cancel}
\usepackage[usenames]{color}
\usepackage{amsmath,amsthm,pdfsync,verbatim,graphicx,epstopdf,enumerate,amssymb,subcaption}
\usepackage[colorlinks=true]{hyperref}
\usepackage{cancel}
\usepackage[framemethod=tikz]{mdframed}

\usepackage{mathtools}
\mathtoolsset{showonlyrefs}
\newcommand{\zero}{0}
\hypersetup{allcolors=blue}
\numberwithin{equation}{section}
\newcommand{\I}{\mathrm{i}}

\newcommand{\wh}{\widehat}

\newcommand{\lb}{\left(}

\newcommand{\rb}{\right)}
\newcommand{\PD}{\partial}

\newcommand{\Beq}{\begin{equation}}
	\newcommand{\Eeq}{\end{equation}}
\newcommand{\beq}{\begin{equation*}}
	\newcommand{\eeq}{\end{equation*}}
\newcommand{\bal}{\begin{align}}
	\newcommand{\eal}{\end{align}}

\newcommand{\g}{\gamma}

\usepackage{mathtools}

\newcommand{\B}{\beta}
\newcommand{\bp}{\begin{prob}}
	\newcommand{\ep}{\end{prob}}
\newcommand{\bpr}{\begin{proof}}
	\newcommand{\epr}{\end{proof}}
\renewcommand{\o}{\omega}

\newcommand{\st}{\,:}

\newcommand{\bel}[1]{\begin{equation}\label{#1}}
	\newcommand{\ee}{\end{equation}}

\newcommand{\rtwo}{\mathbb{R}^2}
\newcommand{\rr}{\mathbb{R}}
\newcommand{\zz}{\mathbb{Z}}

\newtheorem{theorem}{Theorem}[section]

\newtheorem{lemma}[theorem]{Lemma}

\newtheorem{example}{Example}[section]

\theoremstyle{definition}
\newtheorem{defn}{Definition}[section]

\newtheorem{rem}{Remark}[section]

\newcommand{\rn}{\mathbb{R}^n}
\newcommand{\R}{\mathbb{R}}
\newcommand{\D}{\mathrm{d}}

\newcommand{\Rb}{\mathbb{R}}
\newcommand{\Dc}{\mathcal{D}}

\newcommand{\A}{\alpha}
\newcommand{\vp}{\varphi}

\usepackage[usenames]{color}
\usepackage{amsmath,pdfsync,verbatim,graphicx,epstopdf,enumerate}

\newcommand{\wt}{\widetilde}

\newcommand{\Cc}{\mathcal{C}}
\newcommand{\Ec}{\mathcal{E}}
\newcommand{\Fc}{\mathcal{F}}

\newcommand{\Sb}{\mathbb{S}}

\newcommand{\Zb}{\mathbb{Z}}

\renewcommand{\o}{\omega}

\renewcommand{\o}{\omega}

\newcommand{\vperp}{v^\perp}
\newcommand{\wf}{\text{W\!F}}
\newcommand{\sparen}[1]{\left\{#1\right\}}
\newcommand{\paren}[1]{\left(#1\right)}
\newcommand{\drr}{\mathbb{R}\setminus \{0\}}
\newcommand{\Xv}{\mathscr{X}_v}

\graphicspath{{./figures/}}

\usepackage[]{amsmath}
\usepackage[]{amsfonts}
\usepackage[]{fancyhdr}
\usepackage[]{graphicx,wrapfig}
\usepackage{enumitem}
\usepackage{array}
\usepackage{mathrsfs}

\theoremstyle{plain}

\title{Microlocal analysis of the divergent beam transform}

\author[Ambartsoumian, Finch, Krishnan and Quinto]{Gaik Ambartsoumian$^{\dagger}$, David Finch$^{\diamond}$, Venkateswaran P.\ Krishnan$^{\flat}$, \\and Eric Todd\ Quinto$^{\ast}$}
\address{$^{\dagger}$Department of Mathematics, University of Texas at Arlington, USA\newline
\indent E-mail: {\tt gambarts@uta.edu}
\newline
\indent $^{\diamond}$Department  of Mathematics, Oregon State University, USA
\newline
\indent 
E-mail: {\tt finchd@oregonstate.edu}
\newline
\indent $^{\flat}$Tata Institute of Fundamental Research - Centre for
Applicable Mathematics,  
\newline 
\indent
Bangalore, India,
E-mail: {\tt vkrishnan@tifrbng.res.in}
\newline
\indent $^{\ast}$Department of Mathematics, Tufts University, USA, 
E-mail: {\tt todd.quinto@tufts.edu}}

\begin{document}
\begin{abstract}
The principal object of this study is the divergent beam transform in the plane that maps a function to a two-parameter family of its integrals along closed rays (half-lines).  Each ray originates at a point in the plane, and it extends in a direction determined by this point of origin.  We analyze the microlocal properties of this transform. In particular, we establish an inclusion relating the wave front set of the transform data to that of the underlying image function. We further show that the wave front set of the Schwartz kernel is contained in the union of two Lagrangian submanifolds of $T^{*}\Rb^2\times T^{*}\Rb^2$ and that the kernel belongs to an $I^{p,l}$ class of paired Lagrangian distributions. 
Using our microlocal results, we discuss the Sobolev mapping properties of the transform.
Numerical simulations are presented to illustrate and validate the theoretical results. In addition, we discuss the implications of our analysis for V-line transforms arising in certain imaging applications.
%
\end{abstract}
\maketitle

\section {Introduction}\label{Sect:intro}

The divergent beam transform (DBT) maps a function to a family of its integrals along closed rays (half-lines). Generalized Radon transforms of this type have long been studied in connection with X-ray computed tomography, where the vertex of each ray represents the radiation source and the function describes a property of the object being imaged. In that setting, it is natural to assume that the function is compactly supported and that its support does not contain the vertices of the integration rays \cite{hamaker1980divergent, NattererBook}. Interest in the DBT has recently been renewed because of its role in single-scattering tomography, where it serves as a building block for more complex operators, including the broken ray (V-line) transform \cite{amb_2012, Ambartsoumian_Moon_broken_ray_article, ambartsoumian2016numerical, FMS-PhysRev-10, Florescu-Markel-Schotland, florescu2018, FMS-09, Kats_Krylov-13, Kats_Krylov-15, walker2019broken}, the star transform \cite{AAL-PDE-Alg_Geom, Amb_Lat_Star, star-transform}, and the conical Radon transform \cite{Amb_Lat_Conic, gouia2014analytical, AGZ_conical}. A key distinction in this setting is that the vertices of the integration rays may lie within the support of the function, as they correspond to particle-scattering locations. {Many of the key properties of the DBT, as well as the mathematical techniques required to analyze them, differ significantly in these two setups. While the case with vertices outside of the support can often be treated with methods used to study the classical X-ray transform, the case with vertices inside the support is more complex and may require novel and intricate ideas. Various generalizations of the DBT and the associated composite operators have also been introduced and studied for vector and tensor fields; see, for example, \cite{Amb_Lat_Mish, Amb_Lat_Mish-num, Amb-Mish-Zam, Amb-Mish-Zam-num, Amb-Mish-Zam-curvy, Rahul_tensor, Rohit_vector_V-line_disc,  jathar2025weighted}. For a more detailed discussion of the imaging applications of these transforms and the corresponding mathematical models, see \cite{Ambartsoumian-book}.

It is straightforward to observe that the full family of rays in $\mathbb{R}^n$ has $2n-1$ degrees of freedom. Consequently, the inverse problem for the DBT associated with this family is overdetermined. To obtain a formally determined inverse problem, one must restrict the set of integration rays to an $n$-dimensional subfamily. Motivated by imaging applications, nearly all of the references cited above consider operators built from DBTs whose vertices vary freely and whose ray directions are uniquely determined by the vertex locations. In this paper, we study DBTs of precisely this type (see Definition \ref{DBT-Defn} below).

Various authors have studied 
the injectivity properties, kernel and range descriptions, and inversions of the aforementioned operators. At the same time, the research dedicated to the study of their microlocal properties has been limited. The propagation of the singularities of a distribution by the DBT and some associated broken ray transforms in the case of constant and radial ray directions has been analyzed by Sherson in \cite{Sherson}. In particular,  the author obtained certain inclusion relations for the wave front set of the transform data in terms of the wave front set of the original image function. Some observations and proofs for the same problem are discussed in a recent book \cite{SU-Book}. We also mention \cite{Rosenblatt-microlocal-V-lines}, in which microlocal properties of the V-line transform are studied when the vertex is not in the support of the object.

In this article, we present a systematic study of the microlocal properties of the DBT with variable ray directions. Our work starts from coauthor Finch's results, which generalize \cite{Sherson} to variable ray directions and were presented in \cite{Finch-presentation}. 

 We first provide detailed proofs of those results. 
 In addition, we prove that the Schwartz kernel of the DBT is in a specific  $I^{p,l}$ class of singular Fourier integral operators.  We use this to compare the strengths of true singularities (image features) and added singularities (artifacts) in the measured data, and we verify these findings using several numerical simulations. 

The rest of the paper is organized as follows. In Section \ref{Sect:MR} we formulate and characterize the wave front set of the DBT. We provide background for the proof in Section \ref{Sect:Prel} and the proof in Section \ref{Sect:Proof}.  Section \ref{Sect:Ipl} contains the results on $I^{p,l}$ classification of the Schwartz kernels of the DBT. Section \ref{Sect:mapping} discusses the Sobolev mapping properties of the DBT, with the details for one case deferred to the Appendix. 
 The numerical simulations are presented in Section \ref{Sect:NS}. We finish the main text with some Additional Remarks and Acknowledgments. 


\section{Main results}\label{Sect:MR}
\begin{defn}\label{DBT-Defn} Let $v(x)$ be a smooth unit vector field on $\mathbb{R}^2$ and initially let $f\in \Dc(\mathbb{R}^2)$. The divergent beam transform (DBT) of $f$ is defined as (see Fig. \ref{fig1}): 
\begin{equation}\label{X_v}
\mathscr{X}_vf(x)=\int_0^\infty f(x+tv(x))\,\D t.
\end{equation}
\end{defn}

\begin{figure}[ht]
\centering
\includegraphics[height=4.6cm]{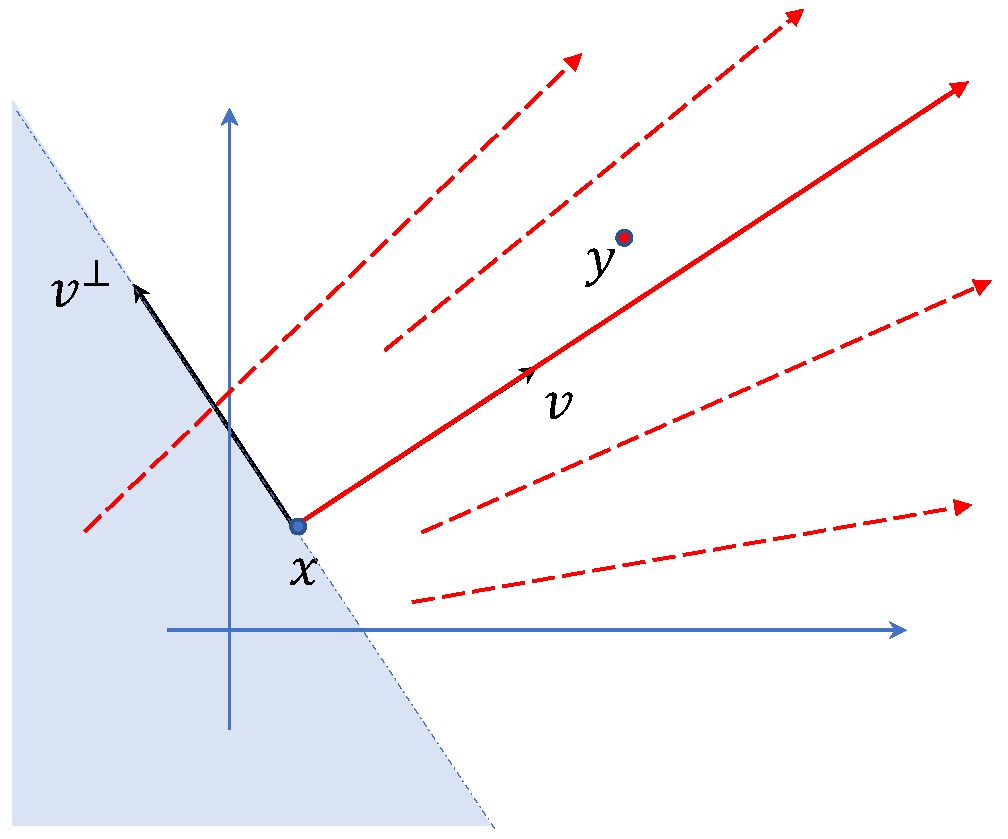}
\caption{Divergent beam transform.}
\label{fig1} 
\end{figure}

\vspace{2mm}
As we show below, this definition can be extended to compactly supported distributions. 

Our first result gives microlocal regularity of $\Xv$ under fairly general conditions.

\begin{theorem}\label{thm:WFXVU} Let $v:\rtwo\to \Sb^1$ be a smooth
vector field.  Assume $\vperp$ is not an eigenvector of $(Dv)^t$ with negative eigenvalue, where $Dv$ is the Jacobian of $v$.  Then, $\Xv:\Ec'(\rtwo)\to\Dc'(\rtwo)$ is
continuous. Furthermore, the  wave front set (denoted by WF)  of
$\mathscr{X}_{v}f$ satisfies the following inclusion:     
\begin{equation}\label{WFXVU}\begin{aligned}
WF(\mathscr{X}_v f)&\subset
 \left\{(x,\sigma(-v^\perp-t (Dv)^t v^\perp)\st \exists\, t>0\,\mbox{ s.t. } (x+tv,-\sigma v^{\perp})\in W\!F(f)\right\}\\
 &\qquad \cup WF(f).\end{aligned}
\end{equation} 
\end{theorem}

This theorem is valid if the vector field $v$ is defined on an arbitrary open set $\Omega\subset \rtwo$.  In this case, $\Xv:\Ec'(\rtwo)\to \Dc'(\Omega)$  since, $\Xv f$ is defined for all compactly supported $f$.  The proof changes only slightly when $v:\Omega\to \Sb^1$, and these changes will be given in Remark \ref{rem:Omega}.

%
%
%
%
%
%

\begin{rem}
Containment \eqref{WFXVU} shows that $\wf(f)$ might be recovered from $\Xv f$, but singularities of $f$ conormal to the ray $\sparen{x+tv(x)\st t>0}$  can cause  singularities at the vertex $x$ in direction $(-v^\perp - t(Dv)^t v^\perp)$.  This will be demonstrated through reconstructions from simulations in Section \ref{Sect:NS}.

If $f$ has no singularities conormal to the open ray $\mathscr{R}^+=\{x_0+tv\st t>0\}$, then the $\Xv f$ will have no singularity on $\mathscr{R}^+$ conormal to $v$ because, loosely speaking, singularities of $f$ conormal to $v$ flow out in the $-v$ direction by $\Xv$.

For constant vector fields, the formula simplifies:
\begin{equation}\label{WFXVUc0nst}
WF(\mathscr{X}_{v=const.} f)\subset
WF(f)\cup \left\{(x,-\sigma v^\perp)\st \exists\, t>0\,\mbox{ s.t. } (x+tv,-\sigma v^{\perp})\in W\!F(f)\right\}.
\end{equation} 
In this case, conormal singularities can get transferred in the $-v$ direction in the following sense. 
If $f$ has a singularity at $(x_0,\sigma \vperp)$ for some $\sigma\in \Rb\setminus \{0\}$, then that singularity can be transferred to  singularities conormal to $v$ at all points on the ray $\mathscr{R}^- =\{ x_0-tv\st t>0\}$.  This can cause streak artifacts in $\Xv f$, as demonstrated in Example \ref{ex:constant-NS}.  

\end{rem}

Our second main result is a characterization of the Schwartz kernel of the divergent beam transform as an $I^{p,l}$ class distribution. We refer to \S \ref{Sect:Prel} for the definition of $I^{p,l}$ classes. 
 \begin{theorem}\label{thm:Ip,l}
    Let $v:\rtwo\to \Sb^1$ be a smooth vector field, and let $\mathscr{X}_v$ be the associated divergent beam transform. Assume that $v^{\perp}$ is not an eigenvector of $\lb D v\rb^{t}$ with nonzero eigenvalue. Then the Schwartz kernel $K_{\mathscr{X}_v}$ of $\mathscr{X}_v$ is a distribution associated to the pair of cleanly intersecting Lagrangians, 
    \Beq\label{Lagrangians-General Case}\begin{aligned}
    \Delta&=\{(x,x,-\xi,\xi), \xi \neq 0\} \mbox{ and } \\
\Lambda&=\left\{\left(x,x+tv,\sigma(-v^\perp-t (Dv)^t v^\perp,
v^\perp)\right), t\in \Rb, \sigma\in \Rb\setminus
\{0\}\right\}.\end{aligned}
    \Eeq
    More precisely, $K_{\mathscr{X}_v}\in I^{p,l}(\Delta, \Lambda)$ with $p=l=-\frac{1}{2}$.
\end{theorem}

This theorem will be proved in Section \ref{Sect:non-constant-Ip,l}. 

\begin{rem}
    In contrast to the statement in Theorem \ref{thm:WFXVU}, in the statement of the above theorem, we have imposed the condition that $v^{\perp}$ is not an eigenvector of $(Dv)^t$ with \emph{nonzero} eigenvalue. This ensures that the Lagrangian $\Lambda$ is not a manifold with boundary as required in the theory of $I^{p,l}$ classes; see \cite{Guillemin-Uhlmann}.
\end{rem}


\begin{rem}\label{Dvtvp}
The statement of both theorems can be sharpened using the following calculation for $(Dv)^tv^\perp$. We have assumed that $v$ is a unit vector field, so both partials of $v_1^2 + v_2^2$ are zero. We substitute the ensuing relations in the middle step below.
\begin{align*}
(Dv)^t v^{\perp} &= \left[ \begin{array}{c} -v_2 \frac{\partial v_1}{\partial x_1}+v_1\frac{\partial v_2}{\partial x_1}\\ -v_2 \frac{\partial v_1}{\partial x_2} +v_1 \frac{\partial v_2}{\partial x_2}\end{array}\right] \\
&= \left[ \begin{array}{c}-v_2 \frac{\partial v_1}{\partial x_1}-v_2\frac{\partial v_2}{\partial x_2} -v_1\frac{\partial v_1}{\partial x_2}+v_1\frac{\partial v_2}{\partial x_1}\\ -v_2 \frac{\partial v_1}{\partial x_2} +v_2 \frac{\partial v_2}{\partial x_1} +v_1\frac{\partial v_1}{\partial x_1}+v_1 \frac{\partial v_2}{\partial x_2}\end{array}\right] \\
&= \left(\frac{\partial v_2}{\partial x_1} -\frac{\partial v_1}{\partial x_2}\right) v + \left(\frac{\partial v_1}{\partial x_1} + \frac{\partial v_2}{\partial x_2}\right) v^{\perp}.
\end{align*}

This gives the criterion that $v^{\perp}$ is an eigenvector of $(Dv)^t$ only at those points where the rotation of $v$, $\left(\frac{\partial v_2}{\partial x_1} -\frac{\partial v_1}{\partial x_2}\right)=0$ (equivalently, $Dv$ is symmetric), and the eigenvalue is the divergence of $v$. 

Moreover, on any compact set $A$, the divergence of $v$ is bounded, so the conclusions of both theorems are valid for all points $x$ for an open interval of $t$ containing $t=0$, which can be taken to be locally uniform in $x$.
\end{rem}


\begin{rem}\label{rem:p,l}Since  $p=l=-1/2$,  by the discussion
following Definition \ref{def:Ipl}, 
the Schwartz kernel $K_{\Xv}$ is of order $-1$ on $\Delta\setminus
\Lambda$ and order $-1/2$ on $\Lambda \setminus \Delta$
\cite{Guillemin-Uhlmann}. Hence, microlocally, the operator $\Xv$ is smoothing of order $1$ on $\Delta\setminus \Lambda$. On the other hand, $K_{\Xv}$ being of order $-1/2$ on $\Lambda\setminus \Delta$ does not mean that $\Xv$ is smoothing of some order on 
$\Lambda\setminus
\Delta$. The Sobolev mapping properties of this transform are connected to the nature of the canonical left and right projection maps from $\Lambda\setminus \Delta$.   
We will study 
this more completely in Section \ref{Sect:mapping}. 
\end{rem}


\vspace{3mm}
\section{Preliminaries}\label{Sect:Prel}
In this section, we state all the preliminary results required in the proofs of the main results. For distributions and functional analysis, we follow the conventions in  \cite{Rudin:FA}, and for microlocal analysis  \cite{Horm-1, Hormander3, KrQu-chapter}.  Because we consider only $\rn$, we will identify $T^*\rn$ with $\rn\times \rn$.

For the proof of Theorem \ref{thm:WFXVU}, we require the following three results from \cite{Horm-1}.
\begin{theorem}[{\cite[Th 8.2.4, p.\ 263]{Horm-1}}]\label{thm:normals} Let $X$ and $Y$ be open subsets of $\mathbb{R}^m$ and $\mathbb{R}^n$ respectively, and let $f:X\to Y$ be a $C^\infty$ map. Denote the set of normals of the map by 
\begin{equation}\label{normals}
    N_f=\left\{(f(x),\eta)\in Y\times\mathbb{R}^n\st ~^t\!f'(x)\,\eta=0\right\}.
\end{equation}
Then the pullback $f^*u$ can be defined in one and only one way for all $u\in \mathscr{D}'(Y)$ with 
\begin{equation}\label{N_WF}
N_f\cap W\!F(u)=\emptyset,
\end{equation}
so that $f^*u=u\circ f$ when $u\in C^\infty$, and for any closed conic subset $\Gamma$ of $Y\times\mathbb{R}^n\setminus 0$ with $\Gamma\cap N_f=\emptyset$ we have a continuous map $f^*:\, \mathscr{D}'_\Gamma(Y)\to \mathscr{D}'_{f^*\Gamma}(X)$, where
\begin{align}
\mathscr{D}'_\Gamma(Y)  &=\left\{ u\in \mathscr{D}'(Y), \; W\!F(u) \in \Gamma \right\}, \label{distr-subscript}\\
f^*\Gamma &=\left\{\left(x, ~^t\!f'(x)\,\eta\right)\st\left(f(x),\eta\right)\in\Gamma \right\}. \label{pull-Gamma}
\end{align}
In particular, we have for every $u\in\mathscr{D}'(Y)$ satisfying (\ref{N_WF})
\begin{equation}\label{pullback-WF}
    W\!F(f^*u)\subset f^*W\!F(u).
\end{equation}
\end{theorem}

\begin{theorem}[{\cite[Th 8.2.9, p.\ 267]{Horm-1}}]\label{thm:WF-of-product}  If $u\in\mathscr{D}'(X)$ and $v\in\mathscr{D}'(Y)$ then
\begin{eqnarray}\label{WF-of-product}
    W\!F(u\otimes v)\subset \left[W\!F(u) \times W\!F(v)\right]&\cup&\left[(\operatorname{supp}u\times\{0\})\times W\!F(v)\right]\nonumber\\
    &\cup& \left[W\!F(u)\times(\operatorname{supp}v\times\{0\})\right].
\end{eqnarray}
\end{theorem}

\begin{theorem}[{\cite[Th 8.2.13, p.\ 268]{Horm-1}}]\label{thm:Horm-13} Let $X\subset\mathbb{R}^n$ and $Y\subset \mathbb{R}^m$ be open sets and let $K\in\mathscr{D}'(X\times Y)$. Denote the corresponding linear transformation from  $\Dc(Y)$ to $\mathscr{D}'(X)$ by $\mathscr{K}$. There is a unique way of defining (extending) $\mathscr{K}u\in\mathscr{D}'(X)$ for every $u\in\mathscr{E}'(Y)$ with $W\!F(u)\cap W\!F'(K)_Y=\varnothing$, where
\begin{equation}
    W\!F'(K)_Y=\left\{(y,
    \eta)\st (x,y,0,-\eta)\in W\!F(K)\mbox{ for some }x\in X\right\}
\end{equation}
so that the map $\mathscr{E}'(M)\cap \mathscr{D}'_{\Gamma}\ni u\to\mathscr{K}u\in\mathscr{D}'(X)$ is continuous for all compact sets $M\subset Y$ and all closed conic sets $\Gamma$ disjoint with $W\!F'(K)_Y$. We have
\begin{equation}\label{WFKU}
    W\!F(\mathscr{K}u)\subset W\!F(K)_X \cup W\!F'(K)\circ W\!F(u),
\end{equation}
where
\begin{equation}
    W\!F'(K)= \left\{(x,y,\xi,\eta)\st(x,y,\xi,-\eta)\in W\!F(K)\right\}
\end{equation}
is considered as a relation mapping sets in $T^*Y\setminus 0$ to sets in $T^*X\setminus 0$, and
\begin{equation}\label{WFKX}
    W\!F(K)_X\doteq\left\{(x,\xi)\st(x,y,\xi,0)\in W\!F(K)\mbox{ for some }y\in Y\right\}.
\end{equation}
\end{theorem}

Theorem \ref{thm:Ip,l} is a characterization of the Schwartz kernel of the divergent beam transform as an $I^{p,l}$ class distribution; in other words, the Schwartz kernel is a distribution whose wave front set is in the union of two conical Lagrangians intersecting cleanly.  We now give some preliminaries on conormal distributions and a generalization: the $I^{p,l}$ class distributions. $I^{p,l}$ classes were first introduced by Melrose
and Uhlmann \cite{MU}, Guillemin and Uhlmann \cite{Guillemin-Uhlmann} and Greenleaf
and Uhlmann \cite{GU1990a}. 
\begin{defn}\cite[\S 18.2]{Hormander3}
    Let $X\subset \Rb^n$ be open and $Y\subset X$ be a closed embedded submanifold. A distribution $u,$ is said to be conormal to $Y$ of order $m$ (denoted $I^{m}(X,Y)$), if in local coordinates $\{x^1,\cdots,x^n\}=\{x',x''\}\in \Rb^{k}\times \Rb^{n-k}$ such that $Y$ is described by the slice $\{x'=0\}$, $u$ can be written in the form,
    \[
    u(x)=\frac{1}{(2\pi)^{k}}\int e^{\I x'\cdot \xi} a(x,\xi) \D \xi,
    \]
    where $a\in C^{\infty}(X\times \Rb^{k})$ is a standard symbol of order $\mu=m+\frac{n}{4}-\frac{k}{2}$ in the sense that for each compact set $K$ and multi-indices $\A,\B$, we have
    \[
    |\PD_x^{\B}\PD_{\xi}^{\A} a(x,\xi)|\leq C_{K,\A,\B}(1+|\xi|)^{m+\frac{n}{4}-\frac{k}{2}-|\A|},\mbox{ for all } (x,\xi)\in K\times \Rb^{k}.
    \]
\end{defn}
Conormal distributions are, roughly speaking, those distributions on $X$ whose wave front set is contained in $N^{*}Y$. 
\begin{defn}\cite{D}\label{defn:FIO}
    Let $X$ and $Y$ be smooth manifolds of dimension $n_X$ and $n_Y$, respectively. A Fourier integral operator (FIO) of order $m$ is an operator $\Fc: \Ec'(Y)\to \Dc'(X)$ such that the Schwartz kernel $K_{\Fc}$ of $\Fc$ can be locally represented in the form
\begin{equation} \label{eq:KAdef}
K_\Fc(x,y)=\int_{\mathbb{R}^n} e^{\I \vp(x,y,\xi)}a(x,y,\xi)\, \D \xi,
\end{equation}
where $\vp(x,y,\xi)$ is a non-degenerate phase function and $a$ is an amplitude function of order $\mu = m - n/2+(n_X+n_Y)/4$, where $n$ is the dimension of the $\xi$ variable. Non-degeneracy of the phase function $\vp$ means that it is a real-valued, homogeneous function of degree $1$ in $\xi$, $\D_{x,y,\xi}\vp\neq 0$ for all $(x,y,\xi) \in X\times Y \times \Rb^{n}\setminus \{0\}$  and at the set of points $(x,y,\xi)$ such that $\PD_{\xi} \vp(x,y,\xi)=0$, the set $\{ \frac{\PD}{\PD \xi_{j}}\lb \PD_{x,y,\xi} \vp\rb (x,y,\xi)\}$ for $1\leq j\leq n$ is linearly independent \cite{D}. The function $a$ is called an amplitude function, and it satisfies the following amplitude estimate: For each compact set $K\subset X\times Y$ and for each multi-index $\A,\B,\g$, 
\[
|\PD_x^{\B}\PD_y^{\g}\PD_{\xi}^{\A} a(x,y,\xi)|\leq C_{K,\A,\B,\g}(1+|\xi|)^{\mu-|\A|} \mbox{ for } (x,y,\xi)\in K\times \Rb^{n}.
\]
The phase function $\vp$ defines an object called the canonical relation $\Cc$ given by 
\[
\Cc = \Big \{ (x,\sigma\D_x \vp(x,y,\xi); y,  -\sigma\D_y \vp (x,y,\xi)) \in T^* X\times T^{*}Y\setminus \{0\}  \ : \sigma\in \drr,\ \D_\xi \vp (x,y,\xi) = 0 \Big \},
\]
which consists of the twisted wave front set of the Schwartz kernel $K_{\Fc}$. 
\end{defn}

\begin{defn}
    Let $(M,\o)$ be a symplectic manifold, that is, $\o$ is a non-degenerate closed $2$-form on $M$. We say an embedded submanifold $S\subset M$ is a Lagrangian submanifold (Lagrangian for short) of $M$ if $\mbox{dim}(S)=\frac{1}{2}\mbox{dim}(M)$ and $\o|_{S}=0$. 
    
    Let $(M_1,\o_1)$ and $(M_2,\o_2)$ be two symplectic manifolds. A diffeomorphism $F:M_1\to M_2$ such that $F^{*}\o_2=\o_1$ is called a canonical transformation or a symplectomorphism. 
\end{defn}
\begin{defn} Two smooth submanifolds  $M$ and $N$ of a smooth manifold $P$ are said to intersect \emph{cleanly} if $M \cap N$ is a smooth submanifold of $P$ and $T(M \cap N)=TM \cap TN$.
\end{defn}

\begin{example}\label{ex:model}  Let
$\tilde{\Lambda}_0=\Delta_{T^*\rr^n}=\{ (x, \xi; x,
\xi)\st x \in \rr^n, \ \xi \in \rr^n \setminus 0 \}$ be  the diagonal in
$T^*\rr^n \times T^*\rr^n$ and let  $\tilde{\Lambda}_1= \{ (x', x_n, \xi', 0; x',
y_n, \xi', 0)\st x' \in \rr^{n-1},\ x_n\in \rr,\  y_n\in\rr, \ \xi' \in \rr^{n-1} \setminus 0 \}$.
Then $\tilde{\Lambda}_0$ intersects $ \tilde{\Lambda}_1$ cleanly in
codimension $1$ in either of the two submanifolds. Furthermore, with the standard symplectic structure $\o$ on $T^{*}\Rb^n$, if $T^{*}\Rb^n \times T^{*}\Rb^n$ is given the symplectic structure $\o\oplus -\o$, then $\wt{\Lambda}_0$ and $\wt{\Lambda}_1$ are Lagrangian submanifolds of $T^{*}\Rb^n\times T^{*}\Rb^n$. \end{example}

Now we define the class of product-type symbols $S^{p,l}(m,n,k)$.

\begin{defn}\cite{Guillemin-Uhlmann}
$S^{p,l}(m,n,k)$ is the set of all functions $a(z,\xi,\sigma) \in
C^{\infty} ({\rr}^m \times {\rr}^n \times {\rr}^k )$ such that
for every $K \subset {\rr}^m$ and every $\alpha \in {\zz}^m_+,
\beta \in {\zz}^n_+, \gamma \in {\zz}^k_+$ there is $c_{K, \alpha,
\beta,\gamma}$ such
that
\[|\partial_z^{\alpha}\partial_{\xi}^{\beta}\partial_{\sigma}^{\gamma}
a(z,\xi,\sigma)| \le c_{K,\alpha,\beta,\gamma}(1+ |\xi|)^{p- |\beta|} (1+
|\sigma|)^{l-| \gamma|}, \forall (z,\xi,\tau) \in K \times {\rr}^n
\times {\rr}^k.\]
\end{defn}

Since any two sets of cleanly intersecting Lagrangians are equivalent
\cite{Guillemin-Uhlmann}, we first define $I^{p,l}$ classes for the
case in Example \ref{ex:model}.

\begin{defn}\cite{Guillemin-Uhlmann}    Let $I^{p,l}(\tilde{\Lambda}_0,
\tilde{\Lambda}_1)$  be the set of all distributions  $u$
such that $u=u_1 + u_2$  with $u_1 \in \Dc(\rtwo)$
 and $$u_2(x,y)=\int e^{i((x'-y')\cdot \xi'+(x_n-y_n-s) \cdot \xi_n+ s
\cdot \sigma)} a(x,y,s; \xi,\sigma)d\xi d\sigma ds$$  with $a \in
S^{p',l'}$  where $p'=p-\frac{n}{2}+\frac{1}{2}$  and
$l'=l-\frac{1}{2}$.
\end{defn}

Let $(\Lambda_0, \Lambda_1)$ be a pair of cleanly intersecting
Lagrangians in codimension $1$ and let $\chi$ be a canonical
transformation which maps $(\Lambda_0, \Lambda_1)$ into
$(\tilde{\Lambda}_0, \tilde{\Lambda}_1)$ and maps $\Lambda_0\cap
\Lambda _1$ to $\tilde{\Lambda}_0\cap \tilde{\Lambda}_1$, where
$\tilde{\Lambda}_j$ are from Example \ref{ex:model}. Next we define
 $I^{p,l}(\Lambda_0, \Lambda_1)$.

\begin{defn}[\cite{Guillemin-Uhlmann}]\label{def:Ipl}
Let  $I^{p,l}( \Lambda_0, \Lambda_1)$
be the set of all distributions $u$ such that $ u=u_1 + u_2 + \sum
v_i$ where $u_1 \in I^{p+l}(\Lambda_0 \setminus \Lambda_1)$, $u_2 \in
I^{p}(\Lambda_1 \setminus \Lambda_0)$, the sum $\sum v_i$ is locally
finite and $v_i=Aw_i$ where $A$ is a zero-order FIO associated to
$\chi ^{-1}$, the canonical transformation from above, and $w_i \in
I^{p,l}(\tilde {\Lambda}_0, \tilde{\Lambda}_1)$.

If $u$ is the Schwartz kernel of the linear operator $F$, then we say
$F\in I^{p,l}(\Lambda_0,\Lambda_1)$.
\end{defn}

This class of distributions is invariant under FIOs associated to
canonical transformations which map the pair $(\Lambda_0, \Lambda_1)$
to itself and the intersection $\Lambda_0\cap \Lambda_1$ to
itself.   If
$F \in I^{p,l}(\Lambda_0, \Lambda_1)$ then $F \in I^{p+l}(\Lambda_0
\setminus \Lambda_1)$ and $F \in I^p(\Lambda_1 \setminus \Lambda_0)$
\cite{Guillemin-Uhlmann}.  Here by $F\in I^{p+l}(\Lambda_{0} \setminus
\Lambda_{1})$, we mean that the Schwartz kernel of $F$ belongs to
$I^{p+l}(\Lambda_{0}\setminus \Lambda_{1})$ microlocally away from
$\Lambda_{1}$. \\

\section{Proof of Theorem \ref{thm:WFXVU}}\label{Sect:Proof}

\begin{proof} We first write $\Xv f$ as an integral on $\rtwo$ and then write $\Xv f$ as a pullback of a simple distribution under the map in  \eqref{def:G}, and this allows us to simplify the calculation and then use fundamental theorems in \cite[Chapter 8]{Horm-1}, which we will quote as needed.

We first write the  DBT as follows: 
\[
\mathscr{X}_vf(x)=\int_{\mathbb{R}^2} f(y)\;  \delta\left[(y-x)\cdot v^{\perp}(x)\right]\, H\left[(y-x)\cdot v(x) \right] \D y,
\]
where $\delta$ is the (one-dimensional) Dirac $\delta$ distribution, and $H$ denotes the Heaviside function.

Define $G:\mathbb{R}^2\times \mathbb{R}^2\to \mathbb{R}^2$ by 
\bel{def:G}
G(x,y)=\left((y-x)\cdot v^{\perp}, (y-x)\cdot v\right).
\ee

Then the Schwartz kernel of $\mathscr{X}_v$, 
\begin{equation}\label{Schwartz-kernel}
K(x,y)= \delta\left[(y-x)\cdot v^{\perp}(x)\right]\,H\left[(y-x)\cdot v(x)\right],
\end{equation}
can be expressed as a pullback of $\delta\otimes H$ by $G$, i.e.
\begin{equation}\label{K-pullback}
K(x,y)=G^*\left(\delta\otimes H\right) (x,y)=\left(\delta\otimes H\right)(G(x,y)),
\end{equation}
provided the pullback of distributions is well-defined.

To describe the wave front set of the Schwartz kernel
$K(x,y)$, we will use Theorem \ref{thm:normals} (\cite[Th 8.2.4, p.\ 263]{Horm-1}) (also, see p.\ 149 in \cite{Horm-1} for the definition of the pullback of the canonical one-form).

\vspace{2mm}
 In our case, $(x,y)\in X=\mathbb{R}^4$, $Y=\mathbb{R}^2$ and $f=G$. Let us find the $4\times2$ matrix $~^tG'(x,y)$.\\

For $x\in \rtwo$, let $v(x)=v=(v_1,v_2)\in \Sb^1$ and $v^{\perp}=(-v_2,v_1)$. Using the definition of  $G$, we have 
\begin{eqnarray}
    G(x,y)&=&(-y_1 v_2 + y_2 v_1 + x_1 v_2 - x_2 v_1, y_1 v_1 + y_2 v_2 -x_1 v_1 - x_2 v_2).\nonumber
\end{eqnarray}
Recall, that $v_i=v_i(x)$, for $i=1,2$. Then, $~^tG'(x,y)=[G'(x,y)]^t$, where
\begin{eqnarray}
G'&=&
\begin{bmatrix}
G^{(1)}_{x_1} & G^{(1)}_{x_2} & G^{(1)}_{y_1} & G^{(1)}_{y_2}\\
G^{(2)}_{x_1} & G^{(2)}_{x_2} & G^{(2)}_{y_1} & G^{(2)}_{y_2}
\end{bmatrix}\nonumber\\
&=& 
\begin{bmatrix}
v_2 & -v_1 & -v_2 & v_1\\
-v_1 & -v_2 & v_1 & v_2
\end{bmatrix}
+
\begin{bmatrix}
(y-x)\cdot v^{\perp}_{x_1} & (y-x)\cdot v^{\perp}_{x_2} & 0 & 0\\
(y-x)\cdot v_{x_1} & (y-x)\cdot v_{x_2} & 0 & 0
\end{bmatrix}.\nonumber
\end{eqnarray}

To check condition (\ref{N_WF}) and use formula (\ref{pullback-WF}), we need to evaluate $W\!F\left(\delta\otimes H\right)$. To find the latter, we utilize Theorem \ref{thm:WF-of-product} (\cite[Th 8.2.9, p.\ 267]{Horm-1}).

\vspace{2mm}
\noindent Thus, 
 we have
\begin{equation}\label{def-Gamma}
W\!F\left(\delta\otimes H\right)\subset\left\{(0,0,\xi_1,\xi_2)\st  (\xi_1,\xi_2)\neq 0  \right\}\cup\left\{(0,t,\xi_3,0),\,t>0 \ \xi_3\in \drr\right\}\doteq \Gamma_1 \cup \Gamma_2 \doteq \hat\Gamma.
\end{equation}

\begin{rem}\label{Remark1}
Condition (\ref{N_WF}) in our case is satisfied, since $~^t G'(x,y)\,\eta=0$ if and only if $\eta=0$ ($~^t G'(x,y)$ has a $2\times 2$ sub-matrix of nonzero determinant).
\end{rem}

Combining formulas (\ref{K-pullback}), (\ref{pullback-WF}), (\ref{WF-of-product}) and (\ref{def-Gamma}) we get
\begin{equation}
    W\!F (K)=W\!F \left[G^*\left(\delta\otimes H\right)\right]\subset G^*W\!F \left(\delta\otimes H\right)\subset G^*\hat\Gamma.
\end{equation}
Let us now use formula (\ref{pull-Gamma}) to describe $G^*\hat\Gamma=G^*\Gamma_1\cup G^*\Gamma_2$ explicitly.
\begin{equation}
G^*\Gamma_i=\left\{\left(x,y, ~^t G'(x,y)\,\eta\right)\st\left(G(x,y),\eta\right)\in\Gamma_i \right\}
\end{equation}
Notice that $\left(G(x,y),\eta\right)\in\Gamma_1$ implies $x=y$ and $\eta=(\eta_1,\eta_2)\ne0$ is arbitrary. Thus
\[
~^t G'(x,y)\eta=\left[-v^\perp\cdot\eta,\,
-v\cdot\eta,\,
v^\perp\cdot \eta,\,
v\cdot\eta\right]^t=[-\xi,\xi]^t,\; \xi\in \mathbb{R}^2\setminus \{0\}
,\]
and
\Beq\label{Eq0.14}
G^*\Gamma_1=\left\{\left(x,x,-\xi,\xi\right),\; \xi\in\mathbb{R}^2\setminus \{\zero\}\right\}.
\Eeq

Finally, $\left(G(x,y),\eta\right)\in\Gamma_2$ implies $y=x+tv,\; t>0$ and $\eta=(\eta_1,0)$.
Thus
\[
~^t G'(x,y)\eta=\eta_1\left(\left[v_2,\,-v_1,\,-v_2,\,
v_1\right]^t+t\left[v\cdot v^{\perp}_{x_1},v\cdot v^{\perp}_{x_2},0,0\right]^t\right),
\]
and
\Beq\label{Eq0.15}
G^*\Gamma_2=\left\{\left(x,x+tv,\sigma(-v^\perp-t (Dv)^t v^\perp, v^\perp)\right)\st t>0,\; \sigma\in\mathbb{R}\setminus \{0\}, \;\xi\in\mathbb{R}^2\setminus \{\zero\}\right\}.
\Eeq

\vspace{2mm}

Combining  the above results, we obtain that the wave front set of the Schwartz kernel $K$ of the divergent beam transform $\mathscr{X}_v$ satisfies the following relation:
\begin{equation}\label{WFK}
\begin{aligned}&\wf(K)\subset \wt{\Delta}\cup \wt{\Lambda}\ \ \ \text{where}\\
&\wt{\Delta} =  \left\{\left(x,x,-\xi,\xi\right),\; \xi\in\mathbb{R}^2\setminus\{\zero\}\right\},\\ 
&\wt{\Lambda}=
\left\{\left(x,x+tv,\sigma(-v^\perp-t (Dv)^t v^\perp, v^\perp)\right)\st t>0, \sigma\in \drr\right\}
\end{aligned}
\end{equation}


\begin{rem}
    There is another informative description of $\wt{\Lambda}$: $\wt{\Lambda}$  is that portion of the conormal bundle of $(y-x)\cdot v^{\perp}(x)=0$ in $T^*(\mathbb{R}^2\times\mathbb{R}^2)\setminus{0}$ where $(y-x)\cdot v(x) >0.$ This shows immediately that $\wt{\Lambda}$ is a Lagrangian submanifold of the cotangent bundle. 
\end{rem}

 Now we would like to express the wave front set of $\mathscr{X}_v u$ through the wave front sets of $K$ and $u$. To do that, we need to refer to 
 Theorem \ref{thm:Horm-13} (\cite[Th 8.2.13, p.\ 268]{Horm-1}).

\vspace{3mm}

From formulas (\ref{WFK}) and (\ref{WFKX}) it follows that in our case:
\begin{equation}\label{wfKX condition}
    W\!F(K)_X=\varnothing,
\end{equation}
and
\begin{equation}\label{wfKY condition}
    W\!F'(K)_Y=\left\{(x+tv,
    -v^{\perp})\st v^\perp=-t (Dv)^t v^\perp,\, t>0\right\}.
\end{equation}

Therefore, if $v^{\perp}(x)$ is not an eigenvector of $(Dv)^t(x)$ with a negative eigenvalue for any $x$, then $W\!F'(K)_Y=\varnothing$ and $\Xv:\Ec'(\rtwo)\to \Dc'(\rtwo)$ is continuous.

\vspace{1mm}

Finally, assuming that $\vperp(x)$ is not an eigenvector of
$(Dv)^t(x)$ with negative eigenvalue, then the hypothesis of Theorem
\ref{thm:Horm-13} is satisfied, and we can use formula (\ref{WFKU}) to estimate $W\!F(\mathscr{X}_v f)$.   
\[
W\!F'(K)\circ W\!F(f)=\left\{(x,\xi)\st \exists\, (y,\eta)\in W\!F(f) \mbox{ s.t. } (x,y,\xi,-\eta)\in W\!F(K)\right\}.
\]
In our case,
\[\begin{aligned}
 W\!F(K)\subset &\left\{\left(x,x,-\xi,\xi\right)\st x\in \rtwo,\
 \xi\in\mathbb{R}^2\setminus \{\zero\}\right\}\\
&\qquad \cup \left\{\left(x,x+tv,\sigma(-v^\perp-t (Dv)^t v^\perp,
v^\perp)\right)\st x\in \rn,\ t\in \rr, \sigma\in
\drr\right\}.\end{aligned}
\]
Thus, 
\begin{eqnarray*}
&&W\!F(\mathscr{X}_v f)\subset W\!F'(K)\circ W\!F(f) \subset
W\!F(f)\\
&&  \cup \left\{\left(x,\sigma(-v^\perp-t (Dv)^t v^\perp)\right)\st x\in \rtwo,\  \exists\, t>0\,\mbox{ s.t. } (x+tv,- \sigma v^{\perp})\in W\!F(f)\right\},
\end{eqnarray*} and this is exactly \eqref{WFXVU}, and this theorem is proved.
\end{proof}

\begin{rem}\label{rem:Omega} As noted after the statement of Theorem \ref{thm:WFXVU}, this theorem is valid if the vector field $v$ is defined on an arbitrary open set $\Omega\subset \rtwo$ and  $\Xv:\Ec'(\rtwo)\to \Dc'(\Omega)$.

The function  $G$ defined in  \eqref{def:G} will satisfy  $G:\Omega\times \rtwo\to \rtwo$.  The Schwartz kernel $K$ will be defined for functions on $\Omega \times \rtwo$.
Then, when using 
Theorem \ref{thm:normals} (\cite[Th 8.2.4, p.\ 263]{Horm-1}), the set $X=\Omega\times \rtwo$.
In the rest of the proof, one must restrict $x$ to be in $\Omega$. So, for example, the wave front containment \eqref{WFXVU} becomes
\[WF(f)\cup \left\{(x,\sigma(-v^\perp-t (Dv)^t v^\perp)\in
T^*\Omega\st \exists\, t>0\,\mbox{ s.t. } (x+tv,-\sigma v^{\perp})\in W\!F(f)\right\}.\]
\end{rem}

\begin{rem}\label{rem:evector}Note that,  if $v^{\perp}(x)$ is an eigenvector of $(Dv)^t(x)$ with a negative eigenvalue for some $x$, we can still apply $\mathscr{X}_v$ to any compactly supported distribution $u$ such that $W\!F(u)\cap W\!F'(K)_Y=\varnothing$, and relation (\ref{WFKU}) still holds for such distributions.

If the vector field $v$ is defined on a proper open subset $\Omega$ of $\rtwo$, then  Theorem \ref{thm:WFXVU} can be applied for $f\in \Ec'(\Omega)$.
\end{rem}

\vspace{1mm}

\begin{example}\label{ex:sink}
If $v(x)$ is locally an inward-pointing radial vector field with respect to a point, then $v^{\perp}(x)$ is an eigenvector of $(Dv)^t(x)$ with a negative eigenvalue.
Indeed, consider $v(x)=\frac{a-x}{\|x-a\|}$ for $x\neq a$. Then,
\begin{eqnarray}
(Dv)^tv^\perp&=&\frac{1}{\|x-a\|^2}
\begin{bmatrix}
(x_1-a_1)^2-\|x-a\| & (x_1-a_1)(x_2-a_2) \\
(x_1-a_1)(x_2-a_2) & (x_2-a_2)^2 -\|x-a\| 
\end{bmatrix} 	
\begin{pmatrix}
a_2-x_2 \\
x_1-a_1
\end{pmatrix}\nonumber\\ 	
&=&-\frac{1}{\|x-a\|} 
\begin{pmatrix}
a_2-x_2 \\
x_1-a_1
\end{pmatrix}.\nonumber
\end{eqnarray}
Notice that for the outward pointing radial vector field $v(x)=\frac{x-a}{\|x-a\|}$, $v^{\perp}(x)$ is an eigenvector of $(Dv)^t(x)$ with a positive eigenvalue, so Theorem \ref{thm:WFXVU} holds in this case.  By the argument at the end of Remark \ref{Dvtvp}, the conclusion of Theorem \ref{thm:Ip,l} will also hold for $t>-\|x-a\|$.
\end{example}

\begin{example}\label{ex:sol}
Consider the solenoidal vector field 
\[
v(x_1,x_2)=\left(\frac{-x_2}{\sqrt{x_1^2+x_2^2}},\frac{x_1}{\sqrt{x_1^2+x_2^2}}\right)
\] on $\rtwo\setminus\{\zero\}$.
Then, $(Dv)^t\vperp=\frac{1}{\|x\|}v$, so the vector field in this example satisfies the hypotheses of both Theorems \ref{thm:WFXVU} and \ref{thm:Ip,l}. Moreover, if $f(y)=0$ whenever $|y|>1$, then
\[
\mathscr{X}_vf\,(x)=0,\;\mbox{ whenever } |x|>1.
\]
Therefore, in this case, $\Xv$ maps $\Ec'(\rtwo\setminus\{\zero\})$ to distributions supported on bounded sets.

\end{example}

\section{Divergent beam transform as an  
\texorpdfstring{$I^{p,l}$}{"I^{p,l}"} 
class distribution}\label{Sect:Ipl}

In this section, we view the Schwartz kernel of DBT as a distribution associated to two cleanly intersecting Lagrangians. We will consider DBT associated to a constant vector field first, and then generalize it to the non-constant vector field case, under a suitable geometric condition.

In fact, the result for the constant vector field is not new. In section 6.1 of \cite{DH} (see also \cite{Hormander4}, section 26.1), Duistermaat and H\"{o}rmander analyze the wave front sets of the forward and backward fundamental solutions of $D_n = -i \frac{\partial}{\partial x_n}$ on $\mathbb{R}^n$. These have kernels $E^{\pm}_n = \pm i \delta(x'-y') H(\pm (x_n-y_n),$ respectively. The latter (up to the factor of $-i$) is the Schwartz kernel of $\Xv$ when $n=2$ and $v=e_2$. They use their analysis to prove propagation of singularities for real pseudodifferential operators of principal type and construct right parametrices for such operators. Their work predated the introduction of the $I^{p,l}$ classes, but it and its extensions by other authors were the main motivation for the development of the $I^{p,l}$ theory. 

\subsection{Constant vector field case}\label{Sect:constant}
To illustrate our ideas in an important simpler case, we prove the following theorem. 

\begin{theorem}
    Let $v$ be a constant non-zero vector in $\Rb^2$, and let $\mathscr{X}_v$ be the divergent beam transform corresponding to this $v$. Then the Schwartz kernel $K_{\mathscr{X}_v}$ of $\mathscr{X}_v$ is a distribution associated to the pair of cleanly intersecting Lagrangians, 
    \[\begin{aligned}
    \wt{\Delta}&=\left\{(x,x,-\xi,\xi)\st x\in \rtwo,\; \xi\in \rtwo\setminus\{\zero\}
    \right\} \mbox{ and }\\ \wt{\Lambda}&=\left\{\left(x,x+tv,-\sigma v^\perp,
    \sigma v^\perp\right)\st x\in \rtwo,\ t\in \Rb,\ \sigma\neq
    0\right\}. \end{aligned}
    \]
    More precisely, $K_{\mathscr{X}_v}\in I^{p,l}(\Delta, \Lambda)$ with $p=l=-\frac{1}{2}$.
\end{theorem}

\bpr A straightforward computation shows that $\wt{\Delta}$ and $\wt{\Lambda}$ are Lagrangian submanifolds of $T^{*}\Rb^n\times T^{*}\Rb^n$ with the symplectic structure being $\o\oplus \o$ where $\o$ is the standard symplectic structure on $T^{*}\Rb^2$ and that these submanifolds intersect cleanly. 

Without loss of generality, we can assume that the constant vector field $v$ is $(1,0)$. Also, let us first assume that the point $x$ in \eqref{DBT-Defn} is the origin. We then have

\[
Df(0,0)=\int\limits_{0}^{\infty} f(t,0) \,\D t
=\int\limits_{\Rb^2} H(y_1)\delta(y_2) f(y_1,y_2) \D  y_1 \D y_2,
\]
where $H$ and $\delta$ are 1-dimensional Heaviside and Dirac delta distributions, respectively.  Using the Fourier inversion formula, we get

\[
Df(0,0)=\frac{1}{(2\pi)^2}\int e^{\I\lb (y_1-s)\xi_1+y_2\xi_2\rb} f(y) \,\D y \,\D s \,\D \xi.
\]
This leads us to consider the following distribution, 
\[
\mu(y_1, y_2)=\frac{1}{(2\pi)^2}\int\limits_0^{\infty}\int\limits_{\Rb^2} e^{\I[(y_1-s)\xi_1+ y_2 \xi_2]}\, \D \xi\, \D s=\frac{1}{(2\pi)^2}\int\limits_{\Rb}\int\limits_{\Rb^2} H(s) e^{\I[(y_1-s)\xi_1+ y_2 \xi_2]} \D s \D \xi_1 \D \xi_2.
\]
We now recall \cite[Eq 1.3]{Guillemin-Uhlmann}. We have that $\mu\in I^{0}(\Rb^2, \wt{\Lambda}_0,\wt{\Lambda}_1)$, where 
\[
\wt{\Lambda}_0=T_0^{*}\Rb^2,\quad \wt{\Lambda}_1= \{(x,0;0,\zeta_2), x\in \Rb,\, \zeta_2\in \Rb\setminus \{0\}\}.
\]

Next, using the fact that the Fourier transform of the Heaviside function $H$ is  
\[
\wh{H}(\sigma)=-\I\mbox{p.v.}\lb \frac{1}{\sigma}\rb + \pi \delta(\sigma), 
\]
we have 
\[
\begin{aligned} 
\mu(y)&=\frac{1}{(2\pi)^3}\iint e^{\I[(y_1-s)\xi_1+ y_2 \xi_2+s\sigma]} \lb -\I\mbox{p.v.}\lb \frac{1}{\sigma}\rb + \pi \delta(\sigma)\rb \D s \D \xi \D \sigma\\
&=-\frac{\I}{(2\pi)^3}\iint e^{\I[(y_1-s)\xi_1+ y_2 \xi_2+s\sigma]} \mbox{p.v.}\lb \frac{1}{\sigma} \rb \D s \D \xi \D \sigma
+\frac{\pi}{(2\pi)^3} \iint e^{\I[(y_1-s)\xi_1+ y_2 \xi_2+s\sigma]} \delta(\sigma)\D s \D \xi \D \sigma\\
&=-\frac{\I}{(2\pi)^3}\iint e^{\I[(y_1-s)\xi_1+ y_2 \xi_2+s\sigma]} \mbox{p.v.}\lb \frac{1}{\sigma} \rb \D s \D \xi \D \sigma
+\frac{\pi}{(2\pi)^3} \iint e^{\I[(y_1-s)\xi_1+ y_2 \xi_2]} \D s \D \xi.
\end{aligned} 
\]
Let $\vp:\Rb \to \Rb$  be a smooth even cutoff function identically $1$ near $0$. 
We write 
\[
\begin{aligned}
    \mu(y)&=-\frac{\I}{(2\pi)^3}\iint e^{\I[(y_1-s)\xi_1+ y_2 \xi_2+s\sigma]} (1-\vp(\sigma))\mbox{p.v.}\lb \frac{1}{\sigma} \rb \D s \D \xi \D \sigma\\
    &-\frac{\I}{(2\pi)^3}\iint e^{\I[(y_1-s)\xi_1+ y_2 \xi_2+s\sigma]} \vp(\sigma)\mbox{p.v.}\lb \frac{1}{\sigma} \rb \D s \D \xi \D \sigma
+\frac{\pi}{(2\pi)^3} \iint e^{\I[(y_1-s)\xi_1+ y_2 \xi_2]} \D s \D \xi.
\end{aligned}
\]
Let us denote the terms on the right as $k_1, k_2$ and $k_3$.  We first consider $k_2$.  The integrand in the  $\sigma$ integral is a distribution of order one of compact support. This can be seen by writing  the integrand as follows
\bel{PV-vp}\Dc(\rr)\ni f\mapsto \int_\rr \frac{f(\sigma)-f(0)}{\sigma}\vp(\sigma)\,\D \sigma.
\ee 
By using the mean value theorem, we see that \eqref{PV-vp} is a distribution of
compact support of order one. Therefore, the inverse Fourier transform
of the distribution is a smooth function, $g(s)$, that is bounded by
$C(1+|s|)$ for some $C>0$. This changes $k_2$ to the following
\[
    k_2(y)
=\int\limits_{\Rb}\int\limits_{\Rb^2} e^{\I\lb (y_1-s)\xi_1+y_2\xi_2\rb} g(s)\, \D s \, \D \xi.\]  From this, we get that $k_2=g(y_1)\delta(y_2)$, and $k_3$ can be analyzed using the same methods. In fact, taking $g\equiv 1$, we get, $k_3=\pi \delta(y_2)$.

Finally, we consider $k_1$. We note that $k_1$ has a product-type symbol of order $(0,-1)$. Hence $k_1$ is a distribution belonging to an $I^{p,l}$ class. We use \cite[Defn. 3.6]{Guillemin-Uhlmann} to obtain the values of $p$ and $l$. In our context, we have $p'=0, n=2, k=1$. Then we get from this definition that $p=p'+\frac{n}{4}-\frac{k}{2}=0$, and with $l'=-1$, we have $l=l'+\frac{k}{2}=-\frac{1}{2}$. Hence we have that $k_1\in I^{(0,-\frac{1}{2})}$ class. 

We use this to analyze the divergent beam transform starting at any point $x$: 
\bel{D:Hdelta}
Df(x_1,x_2)=\int\limits_0^{\infty} f(x_1+t, x_2) \D t\\
=\int\limits_{\Rb^2} H(y_1-x_1)\delta(y_2-x_2) f(y) \D y.
\ee

Following the same method as in the special case above, we have that the Schwartz kernel of the divergent beam transform is 
\bel{Kfirst}
\begin{aligned} 
K(x_1, x_2,y_1, y_2)&=\int\limits_{\Rb^2}\int\limits_0^{\infty} e^{\I\lb (y_1-x_1-s)\xi_1+(y_2-x_2)\xi_2\rb} \D s \D \xi_1 \D \xi_2\\
&=\int\limits_{\Rb}\int\limits_{\Rb^2} H(s)e^{\I\lb (y_1-x_1-s)\xi_1+(y_2-x_2)\xi_2\rb} \D s \D \xi_1 \D \xi_2\\
&=\int\limits_{\Rb}\int\limits_{\Rb^2} e^{\I\lb (y_1-x_1-s)\xi_1+(y_2-x_2)\xi_2+s\sigma\rb} \lb -\I\,\mbox{p.v.}\lb \frac{1}{\sigma}\rb + \pi \delta(\sigma)\rb \,\D\sigma \,\D s \,\D \xi.
\end{aligned} 
\ee
We can view this  distribution $K(x,y)$ as the pullback of the distribution $\mu(y)$ by the submersion 
\[
G(x,y)=y-x.
\]
\item[] $G^{*}$ is a standard FIO of order $-1/2$.
We know (see for instance, \cite[Lemma 1]{HU}) that $G^{*}$, defined by $G^{*}u(x,y)=u(y-x)$ is a standard FIO of order $-1/2$.
This can also be seen directly as follows. We have 
\[
G^{*}u(x,y)=\int e^{\I(y-x-w)\cdot \xi} u(w)\, \D w \,\D \xi.
\]
From Definition \ref{defn:FIO}, we note that the order of an FIO with symbol of order $\mu$ is $\mu+\frac{n}{2}-\frac{1}{4}(n_X+n_Y)$. In the case we have at hand, $\mu=0, n=2$,  $n_X=4$, and $n_Y=2$. Hence the order of $G^{*}$ is $-1/2$.

The canonical relation of $G^{*}$ is 
\[
C_{G^{*}}=\{(x,y,-\xi,\xi; y-x, \xi)\}.
\]
Recall that we wrote $\mu=k_1+k_2+k_3$. We saw that $k_1\in I^{0,-\frac{1}{2}}(\wt{\Lambda}_0, \wt{\Lambda}_1)$. 
We note that 
\[
C_{G^*}\circ \wt{\Lambda}_0= \{(x,x,-\xi,\xi), \xi \neq 0\}
\]
and 
\[
C_{G^*}\circ \wt{\Lambda}_1=\{(x,(0,-\xi_2); x+t(1,0), (0,\xi_2)), t\in \Rb, \xi_2\neq 0\}.
\]
The compositions of the canonical relation of $G^*$ with $\wt{\Lambda}_0$ and $\wt{\Lambda}_1$ are well-defined. Specifically, there does not exist any covector in either $\wt{\Lambda}_0$ or $\wt{\Lambda}_1$ such that $C_{G^*}\circ \wt{\Lambda}_i$ maps to the $0$ covector.  This is clearly not possible by the structure of $C_{G^*}$. This is the transversal condition in \cite[Prop. 4.1]{Guillemin-Uhlmann}. Now applying \cite[Prop 4.1]{Guillemin-Uhlmann}, we get that $G^{*}k_1\in I^{-\frac{1}{2},-\frac{1}{2}}(G^*\wt{\Lambda}_0,G^*\wt{\Lambda}_1)$. Finally, we have that $G^{*}k_2=g(y_1-x_1)\delta_0(y_2-x_2)$ and $G^{*}k_3=\pi \delta(y_2-x_2)$. Note that $G^{*}k_2$ and $G^{*}k_3$ are standard FIOs of order $-1/2$. Hence $K(x,y)=G^{*}\mu\in I^{-\frac{1}{2},-\frac{1}{2}}(\wt{\Delta},\wt{\Lambda})$. 
\epr

\subsection{Non-constant vector field case}\label{Sect:non-constant-Ip,l}
   
\bpr[Proof of Theorem \ref{thm:Ip,l}] The proof is similar to the constant vector field case, but with slightly more involved computations; we have that $\Lambda$ defined in \eqref{Lagrangians-General Case} is a Lagrangian submanifold of $T^{*}\Rb^2\times T^{*}\Rb^2$ and that $\Delta$ and $\Lambda$ defined in \eqref{Lagrangians-General Case} intersect cleanly.

From \eqref{Schwartz-kernel}, for each $x$, the resulting transform has Schwartz kernel $\delta[(y-x)\cdot v^\perp(x)]H[(y-x)\cdot v(x)]$ and we can use rotation invariance to replace each $y_1-x_1$ by $(y-x)\cdot v(x)$ and $y_2-x_2$ by $(y-x)\cdot v^\perp (x)$ in   \eqref{D:Hdelta} and \eqref{Kfirst}. We get, as before, 
$K = K_1+K_2+K_3$ where 
\Beq\label{K1general}
K_1(x_1, x_2,y_1, y_2)
=\int\limits_{\rtwo}\int\limits_{\Rb^2} e^{\I\lb (y-x)\cdot v(x)-s)\xi_1+((y-x)\cdot v^\perp(x))\xi_2+s\sigma\rb} \lb -\frac{(1-\vp(\sigma))}{\sigma} \rb\D\sigma\D s \D \xi.
\Eeq 

\[K_2(x_1, x_2,y_1, y_2)
=\int\limits_{\Rb}g((y-x)\cdot v(x)) e^{\I\lb (y-x)\cdot v^\perp(x)\xi_2\rb}  \D \xi_2.\]

\[K_3(x_1, x_2,y_1, y_2)
=\pi\int\limits_{\rr} e^{\I\lb (y-x)\cdot v^\perp(x)\xi_2\rb}  \D \xi_2.\]

 Let us show that $K_2$ and $K_3$ are Schwartz kernels of FIOs. Let us check that $\vp(x,y,\xi)=(x-y)\cdot v^{\perp}(x) \xi$ is a phase function. The fact that $\vp$ is real-valued and positively homogeneous of degree $1$ in $\xi$ is clear. We need to establish that $\D_{x,\xi}\vp$ and $\D_{y,\xi}\vp$ are non-vanishing. Since $v^{\perp}$ is non-vanishing, the fact that the second differential is non-vanishing is clear.

 With regard to $\D_{x,\xi}\vp$, we only need to consider points at which $\D_{\xi}\vp=0$. Then if $\D_{x,\xi}\vp=0$, we must have 
 \Beq\label{Eq3.5}
 \begin{aligned} 
 &-\frac{\PD v_2}{\PD x_1}(x_1-y_1)+\frac{\PD v_1}{\PD x_1}(x_2-y_2)-v_2=0,\\
 & -\frac{\PD v_2}{\PD x_2}(x_1-y_1)+\frac{\PD v_1}{\PD x_2}(x_2-y_2)+v_1=0,\\
 &-v_2(x_1-y_1)+v_1(x_2-y_2)=0.
 \end{aligned} 
 \Eeq
 The third equation in \eqref{Eq3.5} shows $y-x=tv$ for some $t\in \rr$. Then, the first two equations can be rewritten to show that $(Dv)^t(-t\vperp)= \vperp$.  Since $\vperp\neq 0$, $t\neq 0$, and $\vperp$ is an eigenvector of $(Dv)^t$  with nonzero eigenvalue $-1/t$. Hence $\D_{x,\xi} \vp$ is non-vanishing as well. Hence we have that $K_2$ and $K_3$ are Schwartz kernels of standard FIOs.

Finally, let us analyze $K_1$ which we reproduce below: 
\[K_1(x_1, x_2,y_1, y_2)
=\int\limits_{\Rb}\int\limits_{\Rb^2} e^{\I\lb (y-x)\cdot v(x)-s)\xi_1+((y-x)\cdot v^\perp(x))\xi_2+s\sigma\rb} \lb -\frac{(1-\vp(\sigma))}{\sigma} \rb\D\sigma\D s \D \xi.\]

Let us denote $(y-x)\cdot v(x)=z_1$ and $(y-x)\cdot v^{\perp}(x)=z_2$. Then in these new variables, we have the distribution $k_1$ from the previous result.
\[
k_1(z_1,z_2)=\int\limits_{\Rb}\int\limits_{\Rb^2} e^{\I[( z_1-s)\xi_1+z_2\xi_2+s\sigma]} \lb -\frac{(1-\vp(\sigma))}{\sigma} \rb \D\sigma\D s \D \xi.
\]
We note that $K_1$ is obtained from $k_1$ by a pullback. Namely, we define  
\[
 G(x,y)=(G^{(1)}(x,y), G^{(2)}(x,y))= \left((y-x)\cdot v(x), (y-x)\cdot v^{\perp}(x)\right).
\]
Then $K_1=G^{*}k_1$. This is the basis for the following calculation in this section.

Next, a straightforward calculation shows that the two wave front sets,
\begin{equation}\label{def:Lambda0}
\Lambda_0=\left\{\left(x,x,-\xi,\xi\right),\; \xi\in\mathbb{R}^2\setminus\{\zero\}\right\}, 
\end{equation} 
and 
\begin{equation}\label{def:Lambda1}
\Lambda_1=\left\{\left(x,x+tv,\sigma(-v^\perp-t (Dv)^t v^\perp, v^\perp)\right),\; t\in \Rb,\;\sigma\in\mathbb{R}\setminus\{0\}\right\}.
\end{equation}
intersect cleanly. That is, $\Lambda_0\cap \Lambda_1$ is a submanifold of either $\Lambda_0$ or $\Lambda_1$ and $T(\Lambda_0 \cap \Lambda_1)=T\Lambda_0 \cap T\Lambda_1$.  

We again consider the map $G$. 
The pullback by this map of $\wt{\Lambda}_0 \cup \wt{\Lambda}_1$ in \eqref{def-Gamma} was already computed in \eqref{Eq0.14} and \eqref{Eq0.15}.

We also note that $G$ is a submersion. Therefore, the pull-back is always defined. Alternatively, we note that, by Remark \ref{Remark1}, the condition required for pull-back is always satisfied.  The pull-back $G^{*}k_1$ is then a well-defined distribution conormal to both $G^{*}\wt{\Lambda}_0$ and $G^{*}\wt{\Lambda}_1$. Since these intersect cleanly, the pull-back distribution $G^{*}k_1=K_1(x_1,x_2,y_1,y_2)\in I^{\wt{p},\wt{l}}(G^{*}\wt{\Lambda}_0,G^{*}\wt{\Lambda}_1)$.  As before, we claim that $\wt{p}=\wt{l}=-\frac{1}{2}$. The same argument as before in the previous result with minor modifications works for the current case as well. We have 
\[
G(x,y)=((y-x)\cdot v(x),(y-x)\cdot v^{\perp}(x)).
\]
Then, since $G$ is a submersion, $G^{*}$ is an FIO of order $-\frac{1}{2}$; see \cite[Lemma 1]{HU}. 

This can also be seen as follows: Using the Fourier transform, we can write 
\[
G^{*}u(x,y)=\int e^{\I(((y-x)\cdot v(x),(y-x)\cdot v^{\perp}(x))-w)\cdot \xi} u(w) \D w \D \xi.
\]
This shows that $G^{*}$ is an FIO of order $-1/2$. Denoting 
\[
A=\begin{pmatrix}
    v_1 & v_2\\ -v_2 & v_1
\end{pmatrix},
\]
the  canonical relation 
\[
C_{G^{*}}=\{(x,y, -\lb A^T\xi\rb_1+\langle \xi, \frac{\PD A}{\PD x_1}(y-x)\rangle, -\lb A^T\xi\rb_2+\langle \xi, \frac{\PD A}{\PD x_2}(y-x)\rangle, -A^{T}\xi;A(y-x),\xi)\}.
\]
Under the assumption that $v^{\perp}$ is not an eigenvector of $(Dv)^t$, we have that the composition is transversal and we get the same conclusion as before; that is $K_1\in I^{-\frac{1}{2},-\frac{1}{2}}(G^*\wt{\Lambda}_0,G^*\wt{\Lambda}_1)$.

We can also derive the same conclusion through an alternative, but related method. We begin with 
\[
k(y)=\iint e^{\I(y_1-s)\xi_1+y_2\xi_2+s\sigma)} a(y,s,\xi,\sigma) \,\D s \,\D \xi \,\D \sigma.
\]
Assume that $a\in S^{0,-1}$ in the frequency variable $\xi$ and $\sigma$, in that order. Then we have established that $k\in I^{0,-\frac{1}{2}}(\wt{\Lambda}_0,\wt{\Lambda}_1)$. As a standard conormal distribution, away from the intersection, $k \in I^{-\frac{1}{2}}(\wt{\Lambda}_0)$ and $k\in I^{0}(\wt{\Lambda}_1)$. Now $G^{*} k\in I^{-1}(G^{*}\wt{\Lambda}_0)$ and $G^{*}k\in I^{-1/2}(G^{*}\wt{\Lambda}_1)$. This implies $G^{*}k\in I^{-\frac{1}{2},-\frac{1}{2}}(G^{*}\wt{\Lambda}_0,G^{*}\wt{\Lambda}_1)$, since in this case $p+l=-1$ and $p=-1/2$, making $l=-1/2$. 
This is consistent with our calculation above. 
\epr 


\section{Geometry and mapping properties}\label{Sect:mapping}
In this section we first examine some geometry related to \eqref{wfKY condition} and then consider the mapping properties of $\Xv$ on Sobolev spaces. The mapping properties depend on the geometry of the second Lagrangian.

There are several identities, similar to the one in Remark~\ref{Dvtvp} and proved in a similar manner, which we record here. 
\begin{lemma}\label{DFforms}
\[(Dv)v = \paren{\frac{\partial v_2}{\partial x_1} - \frac{\partial v_1}{\partial x_2}} v^{\perp}, \  (Dv)v^{\perp} = \paren{\frac{\partial v_1}{\partial x_1} +\frac{\partial v_2}{\partial x_2}}v^{\perp}, \  (Dv^{\perp})v^{\perp} = -\paren{\frac{\partial v_1}{\partial x_1} +\frac{\partial v_2}{\partial x_2}}v.
\]
\end{lemma}

Let $\gamma(\tau)$ be the integral curve of the vector field $v$ at $x_0.$ Thus $\dot{\gamma}=v(\gamma(\tau))$ so $\gamma$ is a unit speed curve and $$\ddot{\gamma}=Dv(\dot{\gamma}) = (Dv)v = \paren{\frac{\partial v_2}{\partial x_1} - \frac{\partial v_1}{\partial x_2}} v^{\perp}.$$ Thus the condition that $\paren{\frac{\partial v_2}{\partial x_1} - \frac{\partial v_1}{\partial x_2}}(x_0)=0$ says that $\gamma$ is second order tangent to the ray $x_0+tv(x_0)$ or that the curvature of $\gamma$ at $x_0$ is zero. Let $\omega(\tau)$ be the integral curve of the vector field $v^{\perp}$ at $x_0.$ Then $\omega$ is also unit speed and $$\ddot{\omega}= 
(Dv^{\perp})v^{\perp} = J (Dv)v^{\perp}= J\paren{\paren{\frac{\partial v_1}{\partial x_1} +\frac{\partial v_2}{\partial x_2}} v^{\perp}}=-\paren{\frac{\partial v_1}{\partial x_1} +\frac{\partial v_2}{\partial x_2}}v,$$ where $J=\begin{bmatrix}0&-1\\1&0\end{bmatrix},$ since $J v^{\perp}=J^2 v=-v.$ If $\omega$ is rightward bending so that $v$ is the principal normal, this says that $-(\frac{\partial v_1}{\partial x_1} +\frac{\partial v_2}{\partial x_2})$ is the curvature of $\omega$ at $x_0$. In the classical geometry of plane curves, the evolute of a plane curve is the locus of centers of curvature. Here $(\frac{\partial v_1}{\partial x_1} +\frac{\partial v_2}{\partial x_2})^{-1}$ is the radius of curvature of $\omega$, and $v$ is the principal normal, so $x_0 + tv(x_0)$ is a point on the evolute of the integral curve when $t=(\frac{\partial v_1}{\partial x_1} +\frac{\partial v_2}{\partial x_2})^{-1}.$ (An extreme case occurs in Example~\ref{ex:sink} where the integral curves of $v^{\perp}$ are circles centered at $a$ and the common evolute is the point $a$.) In view of Remark~\ref{Dvtvp}, we can then identify $\wf(K)_Y$ as points lying on the evolute of some integral curve of the vector field $v^{\perp}$ for which the ray is second-order tangent to the $v$ integral curve at its initial point.

Next, we consider the microlocal continuity of $\Xv$ with respect to Sobolev spaces. The main issue is the continuity of the Fourier integral part, which, as is well known, depends on the geometry of the associated canonical relation as well as the order.  

For the case of $v$ constant, $\Xv$ maps $L^2_c$ to $L^2_{\mathrm{loc}}$ but no better. 
Since the rank of the projections of $\Lambda$ onto each of the factors of $T^*\R^2$ is of constant rank three, then \cite[Th. 4.3.2]{FIOI}  applies to show that $\Xv$ maps $L^2_c$ to $L^2_{\mathrm{loc}}$. To see that there is no smoothing in the transverse direction, consider the following.

\begin{example}\label{Ex:parallel}
Take $v=e_1$ and consider $f(y_1,y_2) = h(y_1) w(y_2)$ where $h$ is a smooth bump function supported in $[0,1]$ and $w$ is a nonzero function in $L^2(\mathbb{R})$. Then $\Xv f(x_1,x_2) = w(x_2) \int_0^1 h (y_1)\, dy_1$ for $x_1 <0$  which is no smoother than $f$. \end{example}

Likewise, in the case of the radial vector field of Example~\ref{ex:sink}, the rank of the projection is everywhere three, as can be easily seen from \eqref{rpro2fac} below,  so $\Xv$ maps $L^2_c$ to $L^2_{\mathrm{loc}}$,  and a similar product example in polar coordinates shows that there is no smoothing.


For general vector fields where $\wf{K}_Y$ is not empty, all statements apply only microlocally in conic neighborhoods disjoint from $\wf{K}'_Y.$

To proceed further, we must examine the differentials of the projections of the Lagrangian $\Lambda$ onto the two factors of $T^*\R^2$. We denote the projection onto the left factor by $\Pi_L$ and the projection onto the right factor by $\Pi_R.$ Using the parametrization of $\Lambda$ given in \eqref{Lagrangians-General Case}, we compute the differential of the projection onto the second factor of $T^{*}\Rb^2\times T^{*}\Rb^2$ (using the coordinates $(x,t,\sigma)$) for $\Lambda$:
\[
\Pi_R(x,t,\sigma)=(x+tv, \sigma v^{\perp}).
\]
We have 
\begin{equation}\label{pro2fac}
D\Pi_R = \begin{bmatrix} I +t Dv & v &0\\ \sigma JDv &0 &v^{\perp}\end{bmatrix}
\end{equation}
where the leftmost entries are $2\times 2$ matrices, while the other entries are vectors. Applying the row operations of adding $(t/\sigma )J$ times the bottom two rows to the top two rows, and then subtracting $\sigma JDv$ times the first two rows from the bottom two, one arrives at 
\begin{equation}\label{rpro2fac}
\begin{bmatrix} I & v & -\frac{t}{\sigma}v\\ 0 &\sigma \rho v& v^{\perp}-t\rho v\end{bmatrix}
\end{equation}
where $\rho = (\frac{\partial v_2}{\partial x_1} - \frac{\partial v_1}{\partial x_2}).$ This has full rank except when $(\frac{\partial v_2}{\partial x_1} - \frac{\partial v_1}{\partial x_2})=0.$ It is known that the ranks of the differentials of the two projections are the same, so away from the image of the singular set $S:= \{(\frac{\partial v_2}{\partial x_1} - \frac{\partial v_1}{\partial x_2})=0\},$ the canonical relation $\Lambda'$ is locally the graph of a canonical transformation. In this case, $\Xv$, when microlocalized away from the diagonal and from the image of $S$, is smoothing of degree equal to the negative of the order by \cite[Th. 4.3.1]{FIOI}.  

Looking at \eqref{rpro2fac} for the case of the solenoidal vector field of  Example~\ref{ex:sol}, one has $\rho = \|x\|^{-1}$, which is nowhere zero on the domain, so the projections have full rank and the Fourier integral part of $\Xv$ is smoothing of degree $1/2$. 

To go further, more detailed knowledge of the singularities of the projections is needed, which in turn requires hypotheses on the vector field $v$. In the Appendix, 
we prove the following result.
\begin{theorem}\label{thm:FFCR}
Let $v:\R^2\to \Sb^1$ be a smooth unit vector field satisfying the condition that whenever the ray $x+tv$ is second order tangent at $x$ to the integral curve of the vector field $v$, then it is not third order tangent, and such that $t$ is restricted so that $(1 + t \mathrm{div}\,v)\neq 0.$ Then $\Lambda'$ is microlocally a fibered folding canonical relation (FFCR) \cite{GU1990b, GU1990c}.
\end{theorem}
As a consequence, by \cite[Cor. 0.2]{GU1990c}, $\Xv$, when suitably microlocalized, is smoothing of degree $1/4.$ 



\clearpage
\section{Numerical simulations}\label{Sect:NS}

In this section, we validate our theoretical results with numerical simulations in three different setups. The first setup corresponds to the DBT with a constant vector field $v(x)$. The second setup deals with the DBT defined via the ``sink''-type inward-pointing radial vector field from Example \ref{ex:sink}. The third setup corresponds to the solenoidal vector field described in Example \ref{ex:sol}.
In all numerical experiments, we first compute the DBT of the data and then postprocess it using the Laplacian operator to emphasize singularities.

 \begin{example}\label{ex:constant-NS}
 In our first example, we consider $v(x)=e_1$.



\begin{figure}[h]
\centering
\includegraphics[height=4.2cm]{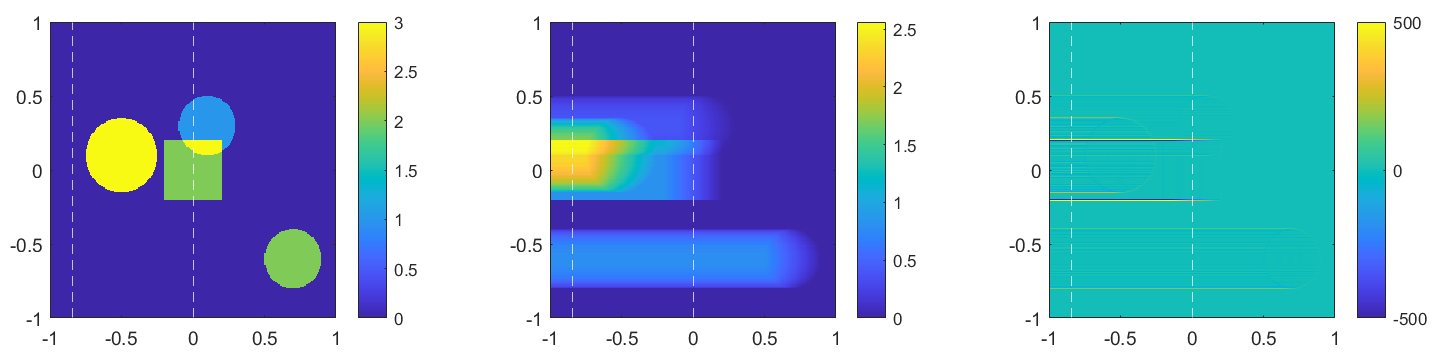}
\caption{Numerical simulations in the case of the constant vector field $v(x)$. The left image depicts the phantom, the middle one depicts its DBT, and the right represents the Laplacian of the DBT. In the latter, we have restricted the color map to the range $[-500, 500]$ to make the image features visible. }
\label{fig-const-2d-sq} 
\end{figure}

\begin{figure}[h]
\centering
\includegraphics[height=7.0cm]{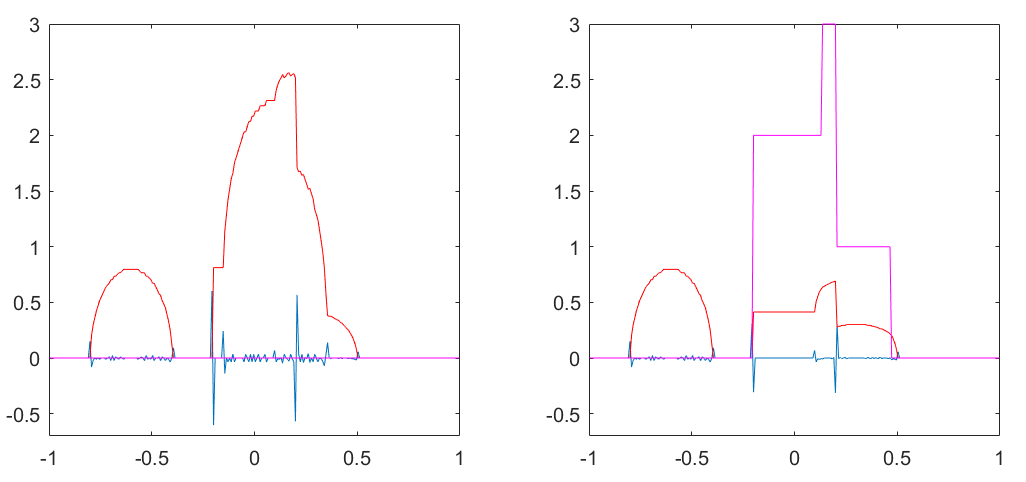}
\caption{Cross-sectional graphs along the dashed white lines in Figure \ref{fig-const-2d-sq}. The magenta graph corresponds to the phantom, the red to its DBT, and the blue corresponds to the Laplacian of the DBT scaled by a factor of $10^{-3}$.}
\label{fig-const-1d-sq} 
\end{figure}
\end{example}

As can be seen from Figures~\ref{fig-const-2d-sq} and \ref{fig-const-1d-sq}, the jump singularities on the horizontal boundaries of the square produce visible singularities and artifacts that are also jump singularities.  This shows that the transform does not smooth either visible singularities or artifacts in Sobolev scale.   The weaker artifact lines originating from the inside of the objects in Figure \ref{fig-const-2d-sq} and the small oscillations in the blue curve in Figure \ref{fig-const-1d-sq} are numerical artifacts. Similar observations can be made in our other simulations below.

\begin{example}\label{ex:sink-NS} 

In our second example, we use the unit vector field $v(x)$ of Example \ref{ex:sink}, pointing towards the lower left corner of the image domain, i.e., the point (-1,-1).




\begin{figure}[h]
\centering
\includegraphics[height=4.5cm]{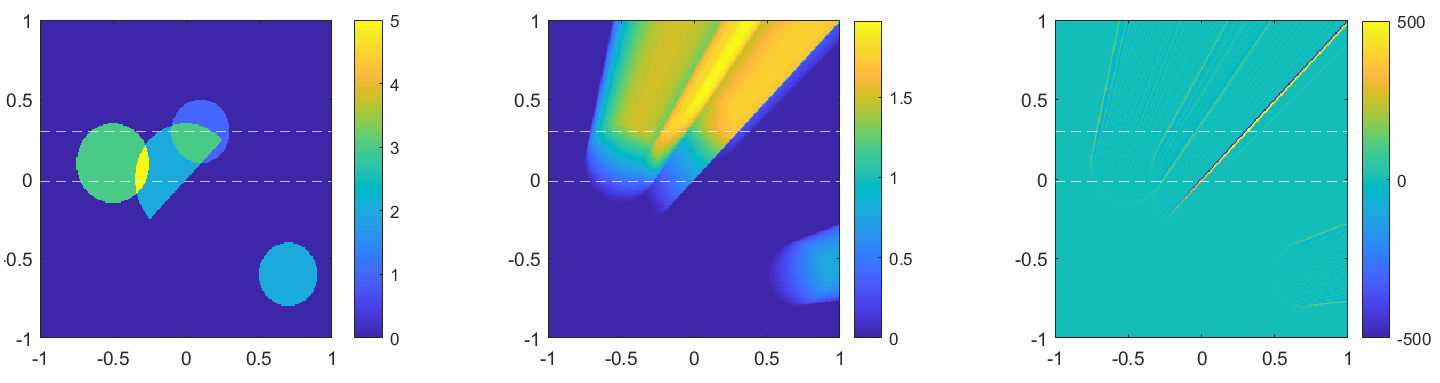}
\caption{Numerical simulations in the case of the inward-pointing radial vector field $v(x)$. The left image depicts the phantom, the middle image depicts its DBT, and the right image represents the Laplacian of the DBT. In the latter, we have restricted the color map to the range $[-500, 500]$ to make the image features visible.}
\label{fig-rad-2d} 
\end{figure}

\begin{figure}[h]
\centering
\includegraphics[height=7.0cm]{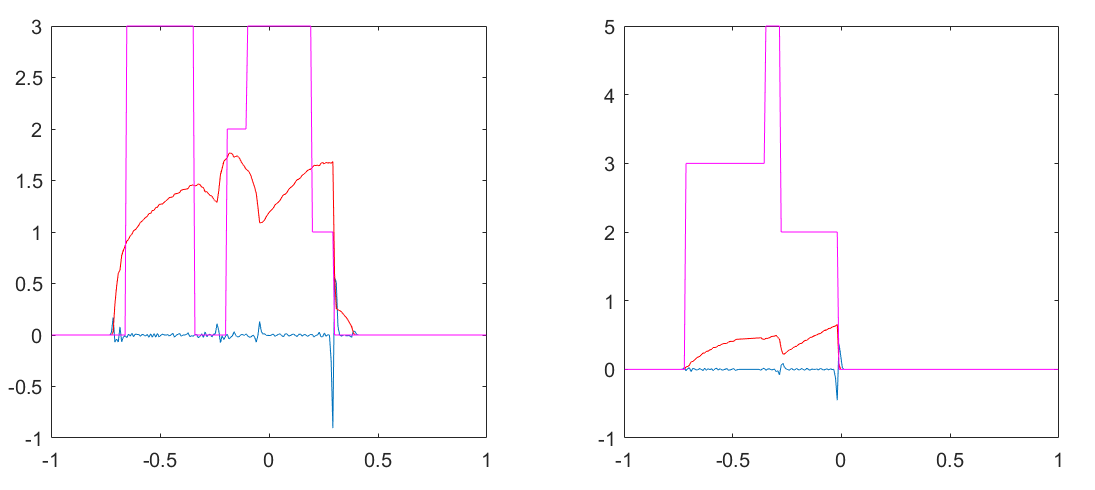}
\caption{Cross-sectional graphs along the dashed white line in Figure \ref{fig-rad-2d}. The magenta graph corresponds to the phantom, the red graph corresponds to its DBT, and the blue graph corresponds to the Laplacian of the DBT scaled by a factor of $10^{-3}$.}
\label{fig-rad-1d} 
\end{figure}
\end{example}


As can be seen from Figures~\ref{fig-rad-2d} and \ref{fig-rad-1d}, the jump singularities on the diameter of the half-disk produce visible singularities and artifacts in the data that are also jump singularities.  This shows that the transform does not smooth visible singularities or artifacts in a Sobolev scale.   

\begin{example}\label{ex:sol-NS}
In our third example, we use the solenoidal vector field from Example \ref{ex:sol}:
\[
v(x_1,x_2)=\left(\frac{-x_2}{\sqrt{x_1^2+x_2^2}},\frac{x_1}{\sqrt{x_1^2+x_2^2}}\right).
\]

\begin{figure}[h]
\centering
\includegraphics[height=3.85cm]{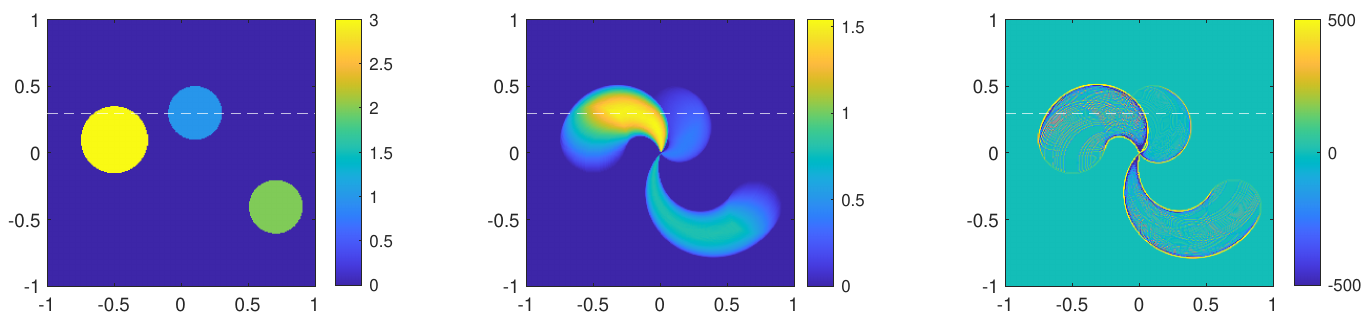}
\caption{Numerical simulations in the case of the solenoidal vector field $v(x)$ described in Example \ref{ex:sol}. The left image depicts the phantom, the middle image depicts its DBT, and the right image represents the Laplacian of the DBT. In the latter, we have restricted the color map to the range $[-500, 500]$ to make the image features visible.}
\label{fig-sol-2d} 
\end{figure}

\begin{figure}[htbp]
\centering
\includegraphics[height=6.4cm, width = 10cm]{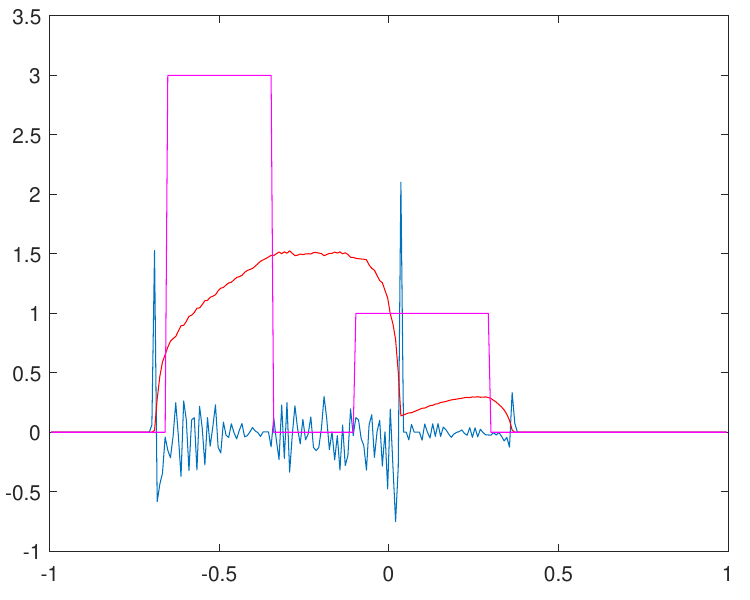}
\caption{Cross-sectional graphs along the dashed white line in Figure \ref{fig-sol-2d}. The magenta graph corresponds to the phantom, the red graph corresponds to its DBT, and the blue graph corresponds to the Laplacian of the DBT scaled by a factor of $10^{-3}$.}
\label{fig-sol-1d} 
\end{figure}


\end{example}

\section{Additional Remarks}\label{sec:Remarks}
Note that Theorems \ref{thm:WFXVU} and \ref{thm:Ip,l} can be used to infer related results for the V-line transform. For $j=1,2$, let $v_j:\rtwo\to S^1$ be a smooth vector field. 
Let $\mathscr{V}_{v_1,v_2} = \mathscr{X}_{v_1}+\mathscr{X}_{v_2}$; then $\mathscr{V}_{v_1,v_2}$ is the V-line transform in directions $v_1$ and $v_2$.  If $v_1$ and $v_2$ both satisfy the hypotheses of Theorem \ref{thm:WFXVU}, then $\wf(\mathscr{V}_{v_1,v_2} f)$ is a subset of the union of the sets on the right of \eqref{WFXVU} for $v_1$ and $v_2$. Similarly,  if $v_1$ and $v_2$ both satisfy the hypotheses of Theorem \ref{thm:Ip,l}, then the Schwartz kernel of $\mathscr{V}_{v_1,v_2}$ is in the sum of the $I^{-1/2,-1/2}$ classes for $\mathscr{X}_{v_1}$ and $\mathscr{X}_{v_2}$. 

By an example of Sherson \cite[Example 4.2.2]{Sherson}, some wave front directions of $f$ can be invisible in $\mathscr{V}_{v_1,v_2} f$ even though it is visible in $\mathscr{X}_{v_1} f$ and $\mathscr{X}_{v_2} f$.  This shows that cancellation can occur when adding the divergent beam transforms to get a V-line transform, and it is not reflected in the wave front containment that follows from \eqref{WFXVU}. We plan to study more precise wave front results for the V-line transform in future work.

\section*{Acknowledgements}  


We thank the Banff International Research Station for their support of our  Focused Research group, ``Integral Geometry on Manifolds with Singularities, a Microlocal Approach'' (August 17-24, 2025), in which we made substantial progress on this project.  We also thank the Institute for Computational and Experimental Research in Mathematics (ICERM) at Brown University for their support during the 2026 Collaborate@ICERM program, ``Microlocal Analysis of Singular Operators with Application to Nonlinear Models and Statistical Methods in Tomography''  (supported by the National Science Foundation under Grant No. DMS-1929284), during which we continued this work and made important advances.  Profs. Krishnan and Quinto thank the organizers of the ``Days on Diffraction'' conference, June 3-7, 2019, at the Steklov Institute in St. Petersburg, Russia, where we began discussing this line of research. Prof.\  Quinto's research was partially supported by Simons Foundation grant MPS-TSM-00708556.

\section*{Appendix}\label{Sect:appen}

The majority of this section is devoted to the proof of Theorem \ref{thm:FFCR}. It concludes with an example of a vector field generating an FFCR.
\bpr[Proof of Theorem \ref{thm:FFCR}]
The mapping $(x,t,\sigma) \to (x, x+tv; -\sigma(\vperp + t(Dv)^t \vperp), \vperp)$ is a diffeomorphism. We make our computations in $(x,t,\sigma)$-space and with $\Lambda$ instead of $\Lambda'$.

What needs to be proved? There are several definitions for fibered folding canonical relation which differ in a few details. We use the one given in Definition 4.1 of \cite{GU1990d}. Let  $X,Y$ be n-dimensional manifolds and $C \subset T^*X\setminus{0} \times T^*Y\setminus{0}$ a canonical relation. Then $C$ is a fibered folding canonical relation if the projections satisfy the following conditions. The projection $\Pi_R: C \to T^*Y\setminus{0}$ is either a local diffeomorphism (full rank) or a Whitney fold along a submanifold $\mathcal{L}$. This means that $D\Pi_R$ drops rank simply by one and that the kernel is not tangent to $\mathcal{L}$. Further, $\Pi_R(\mathcal{L})$ should be an embedded hypersurface. The projection $\Pi_L: C \to T^*X\setminus{0}$ should satisfy that $\Pi_L$ is a local diffeomorphism away from $\mathcal{L}$, $D\Pi_L$ drops rank simply by one on $\mathcal{L}$, with its kernel tangent to $\mathcal{L}$, so that $\Pi_L\vert_\mathcal{L}$ has one dimensional fibers, and that the induced map $\overline{D\Pi_L}$ mapping $l'$ in the fiber above $\Pi_L(l)$ to $G_{n-1,n}T_{\Pi_L(l)}(T^*X)$ by $\overline{D\Pi_L}(l') = D\Pi_L(T_{l'}C)$ is an immersion. Further, $\Pi_L(\mathcal{L})$ should be an embedded symplectic manifold, and $\Pi_L: C\setminus{\mathcal{L}} \to T^*X$ should be injective. In other definitions of FFCR, for example, that in \cite{GU1990c}, it is also required that $\Pi_R(\mathcal{L})$  and $\Pi_L(\mathcal{L})$ are non-radial. We will show that $\Pi_R(\mathcal{L})$ is non-radial so that $C$ is realized as a flow-out.

In the following calculations, we use the notations $$\rho(x) = \paren{\frac{\partial v_2}{\partial x_1}-\frac{\partial v_1}{\partial x_2}}$$ for the rotation of $v$ and $$\eta(x) = \paren{\frac{\partial v_1}{\partial x_1}+\frac{\partial v_2}{\partial x_2}}$$ for the divergence of $v$.

We begin by looking at $\Pi_R$, the right projection: $$\Pi_R(x,t,\sigma) = (x+tv(x); \sigma \vperp).$$
Recalling the calculations of Section 6, $D\Pi_R$ has the form
\begin{equation}\label{dpi}
\begin{bmatrix} I + t Dv & v &0\\ \sigma JDv & 0 &\vperp\end{bmatrix}
\end{equation}
which is row equivalent to

\begin{equation}\label{dpired2}
\begin{bmatrix} I & v & -\frac{t}{\sigma} v\\ 0& \sigma \rho v& \vperp -t \rho v\end{bmatrix}.
\end{equation}
Thus $D\Pi_R$ drops rank by one when $\rho=0$ with kernel the span of $\begin{bmatrix}  -v &1 &0\end{bmatrix}^t.$ 
We claim that $d\rho \neq 0$ when $\rho =0$ so that $S :=\{ \rho(x) =0\}$ is a (union of) smooth curve(s).
To see this, let $\gamma(\tau)$ be an integral curve of the $v$ vector field with $\gamma(0)=x_0 \in S.$ Then $\dot{\gamma} = v(\gamma(\tau))$, $\ddot{\gamma} = Dv(\dot{\gamma}) = Dv(v)=\rho(\gamma(\tau)) \vperp(\gamma(\tau))$ which is zero when $\tau =0.$ Computing the third derivative, $\dddot{\gamma}(x_0) = d\rho(x_o)(\dot{\gamma}) \vperp + \rho(x_0) D\vperp(v).$ Since $\rho(x_0)=0$ and our geometric assumption is that $\gamma$ is not third order tangent to the ray, we see that $d\rho(v)\neq 0$, so $d\rho \neq 0.$
The preceding is independent of the values of $\sigma$ and $t$, so the critical set \begin{equation}\label{Sform}\mathcal{L} = S \times \R^+\times \R\setminus{0}
\end{equation}
 The defining equation of $\mathcal{L}$ is $\rho(x) =0$ and $d\rho (\begin{bmatrix}-v& 1&0\end{bmatrix})= -d\rho(v) \neq 0$
so the kernel of $D\Pi_R$ is not tangent to $\mathcal{L}$.  Since $S$ may consist of multiple curves, we do not claim that $\Pi_R(\mathcal{L})$ is embedded. However, from the condition $d\rho(v(x_0))\vperp \neq 0$ when $\rho(x_0)=0$ it does hold that $\Pi_R(\mathcal{L})$ is locally embedded.

We want to show that $\Pi_R(\mathcal{L})$ is nonradial in the sense that the Hamilton foliation of $\Pi_R(\mathcal{L})$ is linearly independent of the cone axis, so that the $\Lambda'$ can be identified as the flow-out of $\Pi_R(\mathcal{L}).$ The Hamilton foliation is given by the symplectic annihilator of the tangent space to $\Pi_R(\mathcal{L})$ in the tangent space to $T^*\R^2$. Let $s(\tau)$ be a parametrization of (our curve in) $S$ so that $(\tau,t,\sigma) \to (s(\tau) +tv(s(\tau)),\sigma\vperp(s(\tau)))$ is a parametrization of $\Pi_R(\mathcal{L})$. Computing the differential gives:
\begin{equation*}
\begin{bmatrix} s' +t Dv(s(\tau))s' & v(s(\tau)) & 0\\ \sigma D\vperp(s(\tau))s' & 0 & \vperp \end{bmatrix}.
\end{equation*}
The tangent space to $\Pi_R(\mathcal{L})$ is given by the span of the columns. Writing $s' = \alpha v(s) + \beta \vperp(s)$ and using $\rho(s(\tau))=0$ we have \[ 0 = d\rho(s)s' = \alpha d\rho(s)v +\beta d\rho(s)\vperp.\] Since $d\rho(s)v(s) \neq 0$ from our non-degeneracy hypothesis, it must hold that $\beta \neq 0.$ Using that $Dv(v) =0$ when $\rho =0$, we see also that $D\vperp(s)s' = JDv(s)s' = \beta J Dv(s)\vperp =\beta \eta J\vperp = -\beta \eta v$ and $Dv(s)s' = \beta Dv(s)\vperp = \beta \eta \vperp.$ Inserting these evaluations into the Jacobian, we have that the tangent space of $\Pi_R(\mathcal{L})$ is spanned by the vectors (in row form)
\[((1+t\eta)\vperp, -\sigma v), (v,0), (0,\vperp)).\]
Letting $[\cdot,\cdot]$ denote the standard symplectic form on $T^*\R^2$, then for tangent vectors $(\delta x,\delta \xi)$ and $(\delta x',\delta \xi')$ at some point in $T^*\R^2$, $[(\delta x,\delta \xi),(\delta x',\delta \xi')]= \langle \delta x',\delta \xi\rangle - \langle \delta x, \delta \xi'\rangle$ in terms of the standard inner product. To find the symplectic annihilator, we thus seek a vector $(z,w)$ such that 
\begin{align*}
0 &= [(v,0),(z,w)] \\ 0 &= [(0,\vperp),(z,w)] \\ 0 &=[((1+t\eta)\vperp,-\sigma v),(z,w)].
\end{align*}
The first of these equalities implies that $\langle v,w\rangle =0$, the second that $\langle \vperp, z\rangle = 0$ and the third that $(-\sigma \eta) \langle v, z\rangle - (1+t\eta) \langle \vperp, w\rangle =0.$ Thus $w = c_1 \vperp$, $z = c_2 v$, and $c_1 (1+t\eta) +c_2 \sigma \eta =0.$ Thus $(z,w)$ is a  multiple of $((1+t\eta) v, -\sigma \eta \vperp)$ and since $(1+t\eta) \neq 0$  it is linearly independent from the radial vector $(0,\vperp)$. Therefore, $\Pi_R(\mathcal{L})$ is non-radial.

We now show that $\Pi_L$ is an immersion on the fibers of $\Pi_L$ in $\mathcal{L}$.  The projection $\Pi_L$ on the left factor is given by $(x,t,\sigma)\to (x;-\sigma(v^{\perp} +t(Dv)^t v^{\perp}).$ Using the temporary abbreviation $w$ for $v^{\perp} +t(Dv)^tv^{\perp}$,  the differential $D\Pi_L$ is given by
\begin{equation}\label{drho}
\begin{bmatrix} I_2 & &0_2\\ -\sigma w_{x_1} & -\sigma w_{x_2} & -\sigma(Dv)^t v^{\perp}&-w\end{bmatrix},
\end{equation}
which is non-singular if $(Dv)^t v^{\perp}$ and $v^{\perp}$ are linearly independent. Linear independence holds everywhere except on $\mathcal{L}$, making $\Pi_L$ a local diffeomorphism away from $\mathcal{L}$. On the fold surface $\mathcal{L},$ $(Dv)^t v^{\perp} = \eta v^{\perp}$ so $D\Pi_L$ is row equivalent to 
\begin{equation}\label{drhored}
\begin{bmatrix} I_2 && 0_2\\ 0 & -\sigma\eta v^{\perp}& -(1+t \eta)v^{\perp}\end{bmatrix}
\end{equation}
which has rank $3$ and one dimensional kernel with basis $\begin{bmatrix} 0& 0 & 1+ t\eta &-\sigma \eta\end{bmatrix}^t.$ Comparing \eqref{Sform} we see that the kernel is tangent to $\mathcal{L}$. On $\mathcal{L}$, $\Pi_L(x,t,\sigma) = (x,-\sigma(1+t\eta)v^{\perp}),$ the image is $$M:= \{ (x;cv^{\perp}): x\in S, \,c\in \dot{\R}\},$$ which is an embedded submanifold of $T^*\R^2$, and the fiber above $(x,\beta v^{\perp})$ consists of all $(t,\sigma)$ such that $-\sigma(1+t\eta) =\beta.$ To check that the two manifold $M$ is symplectic, we need to see that the symplectic form of $T^*\R^2$ restricted to $M$ is non-degenerate.
As above, let $s(\tau)$ parametrize (one of the curves making up) $S$. Then a basis for the tangent space of $M$ is given by $\frac{d}{d \tau} (s(\tau);cv^{\perp}(s(\tau))=(s',cDv^{\perp}(s')$ and $(0,v^{\perp}).$ Using $[\cdot,\cdot]$ for the symplectic form and its relation to the standard inner product as above, $[(s',cDv^{\perp}(s'),(0,v^{\perp})]=-v^{\perp}\cdot s'.$ Now $v^{\perp}\cdot s' = - v\cdot s'^{\perp}$ so our geometric assumption that $d\rho(v)\neq 0$ can be written $$0 \neq d\rho(v) = v\cdot \nabla\rho = a v\cdot s'^{\perp}$$ for some non-zero constant $a$, since $\nabla \rho$ and $s'^{\perp}$ are both non-trivial normal vectors to $S$. This shows the non-degeneracy of the restriction to $M$ of the symplectic form on $T^*\R^2$. The verification that $\Pi_L: C\setminus \mathcal{L} \to T^*\R^2$ is injective is easily seen since $\Pi_L(x,t,\sigma) = (x; -\sigma(v^{\perp} +t(dv)^t v^{\perp}) = (x; -\sigma t\rho v -\sigma(1+t\eta)v^{\perp})$ and for $x \notin S$, $\rho(x) \neq 0.$ Clearly then, $x$ is determined, whence $v, v^{\perp},\rho, \eta$, and then $\sigma$ and $t$ using that $\rho(x) \neq 0.$

Lastly, it must be shown that $\overline{D\Pi_L}$ is an immersion along the fibers of $\Pi_L$ in $\mathcal{L}$ to the Grassmannian of three-planes in the tangent space to $T^*\R^2$ at the image of the fiber. We take the fiber above $(x,\beta v^{\perp})$ for $x\in S$ which was shown above to be all $(t,\sigma)$ such that $-\sigma(1+t\eta) =\beta.$ The three plane in $T_{(x,\beta)}T^*\R^2$ is the span of the columns of \eqref{drho}. Now on $\mathcal{L}$, the third and fourth columns are multiples of $(0,v^{\perp})^t$, but the partial derivatives of $w$ in the first two columns must be expanded before evaluation on $\mathcal{L}$.
\begin{align*}
w_{x_1} &= t\rho_{x_1}v + t\rho v_{x_1} +(1+t\eta_{x_1})v^{\perp} +(1+t\eta)v^{\perp}_{x_1}\\
w_{x_2} &= t\rho{x_2} +t\rho v_{x_2} + (1_t\eta_{x_2})v^{\perp} +(1+t\eta)v^{\perp}_{x_2}.
\end{align*}
Evaluating on $\mathcal{L}$, we have $\rho=0.$ We may also subtract multiples of $v^{\perp}$ without changing the span of the columns, and we observe that, since $v$ is a unit vector field, 
$v_{x_1}$ and $v_{x_2}$ are multiples of $v^{\perp}.$ Likewise, $v^{\perp}_{x_1}$ and $v^{\perp}_{x_2}$ are multiples of $v$, which we compute by taking the dot product with $v$. The result is that $v^{\perp}_{x_1} = \eta v_2 v$ and $v^{\perp}_{x_2} = -\eta v_1 v.$ Thus the three-plane is the span of the columns of 
$$\begin{bmatrix} 1 & 0 & 0\\ 0&1&0\\ \delta v & \omega v & v^{\perp}\end{bmatrix},$$ where
$\delta = -\sigma t \rho_{x_1}-\sigma(1+t\eta)\eta v_2$ and $\omega = -\sigma t \rho_{x_2} +\sigma (1+t\eta)\eta v_1.$ We may parametrize this three-plane by the orthogonal vector given by the kernel of the transpose. This has the form $\begin{bmatrix} -\delta & -\omega &v\end{bmatrix}^t.$ Along the fiber, $-\sigma(1+t\eta)=\beta$ so we may take $t$ as the parameter and compute the derivative with respect to $t$. We obtain
\begin{equation}\label{lasteq}
\frac{d}{dt}\begin{bmatrix} -\delta\\-\omega\\v\end{bmatrix} = \frac{d}{dt}\begin{bmatrix} \frac{t\beta}{1+t\eta} \rho_{x_1} +\beta \eta v_2\\ \frac{t\beta}{1+t\eta}\rho_{x_2}-\beta \eta v_1 \\ v\end{bmatrix} = -\frac{\beta}{(1+t\eta)^2} \begin{bmatrix} \rho_{x_1}\\\rho_{x_2}\\0\end{bmatrix}
\end{equation}
which is non-zero as $d\rho \neq 0.$ This shows that $\overline{D\Pi_L}$ is an immersion along the fibers of $\Pi_L$ in $\mathcal{L}$ which finishes the proof that $\Lambda'$ is a fibered folding canonical relation.

Finally, we give an example of a smooth unit vector field giving rise to a FFCR.
\epr 
\begin{example}\label{ex:FFCR}
We write our example in the form $v(x) =(\cos\varphi(x), \sin\varphi(x))$, with $\varphi$ a smooth function of $x$. Computing the expressions appearing in the proof above, we 
find that $$ \rho(x) = \nabla\varphi\cdot v,\quad \eta(x)= \nabla{\varphi}\cdot v^{\perp}, \quad d\rho(v) = v\cdot D(\nabla \varphi) (v) +\rho\eta.$$ Taking $\varphi(x) = \frac{1}{2} (x_1^2 +x_2^2)$ then $D(\nabla \varphi) = I$, so $d\rho(v)$ is never zero when $\rho=0.$ Writing $x$ in polar coordinates $x=r(\cos\theta,\sin\theta)$ then $\rho(x) = r\cos(\frac{1}{2}r^2 -\theta)$ which is zero when $\frac{1}{2}r^2 -\theta =(k+ \frac{1}{2})\pi$ for some $k\in \Zb.$ There the divergence achieves its extreme values of $\pm r$ according as $k$ is odd or even, leading to the restriction that $t < \frac{1}{r}$.  

\begin{figure}[h]
\centering
  \begin{subfigure}[b]{0.632\textwidth}
    \centering
    \includegraphics[width=\linewidth]{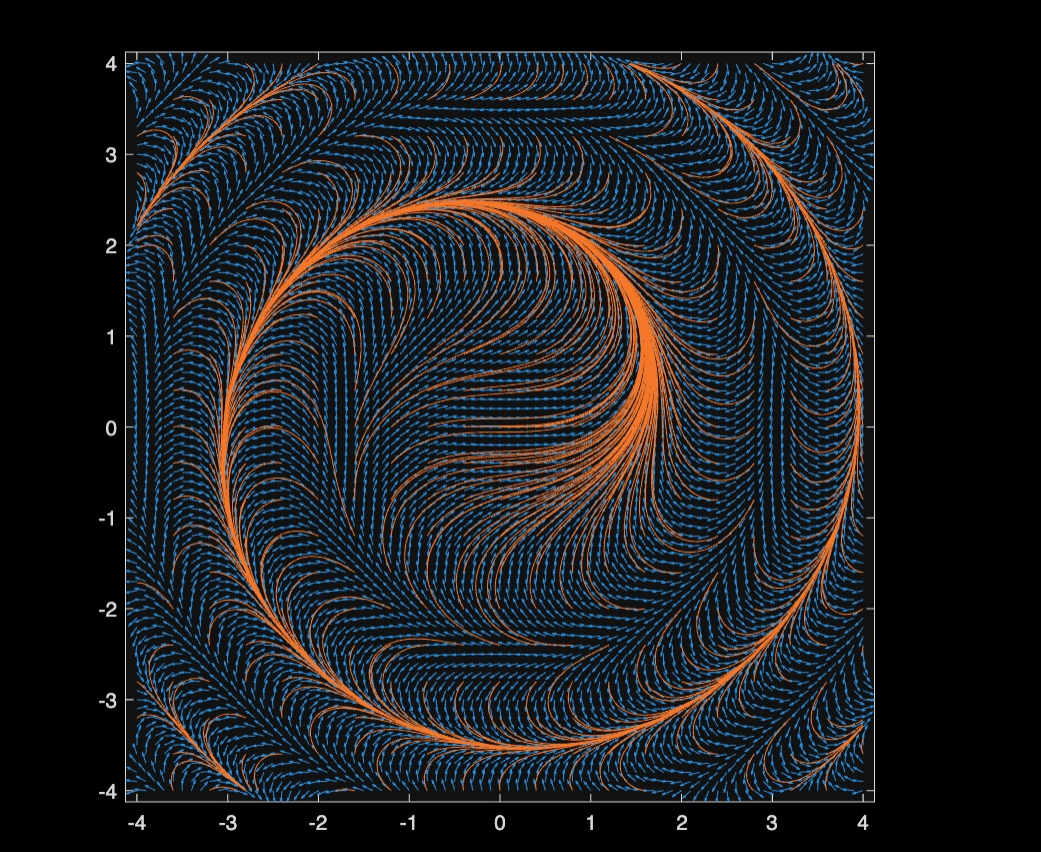}
  \end{subfigure}
  \hfill
  \begin{subfigure}[b]{0.30\textwidth}
    \centering
    \includegraphics[width=\linewidth]{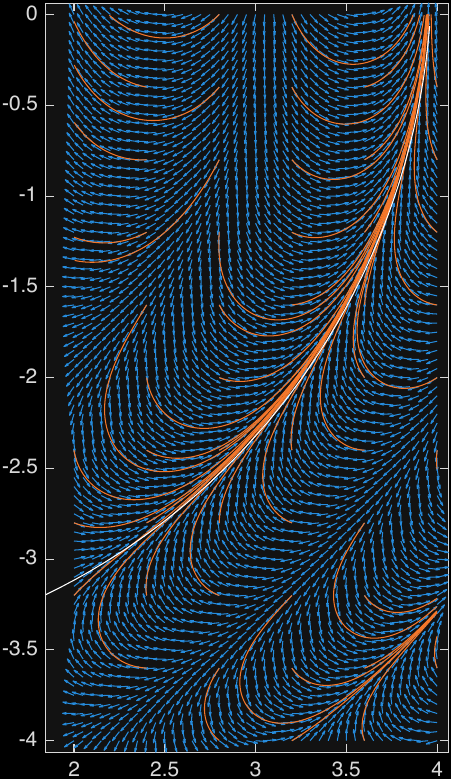}
  \end{subfigure}
\caption{Numerical depiction of the vector field $v(x) =(\cos \varphi(x),\sin\varphi(x))$ with $\varphi(x)=\frac{1}{2}(x_1^2+x_2^2).$ The left figure shows the vector field, in dark blue, and some sample integral curves, in orange. It appears that there is an attracting orbit which spirals outward. The right figure shows a blown-up section of the left figure, along with the curve $\rho=0,$ in white. It can be shown that the vector field $v$ is nearly parallel to the $\rho=0$ curve for large $x$.}
\label{fig-ffcr} 
\end{figure}
\end{example}
\bibliographystyle{plain}
\bibliography{References}
\end{document}